\documentclass[12pt]{amsart}
\usepackage[T1]{fontenc}
\usepackage[sc]{mathpazo}
\usepackage{amsmath,amssymb,amsthm}
\usepackage{mathrsfs}
\usepackage[margin=1.05in]{geometry}
\usepackage{hyperref}
\usepackage{xcolor}
\usepackage{graphicx}
\usepackage{tikz}
\usetikzlibrary{arrows.meta,arrows,decorations.pathreplacing}
\usepackage{microtype}
\newtheorem{theorem}{Theorem}[section]
\newtheorem{definition}
[theorem]{Definition}
\newtheorem{lemma}[theorem]{Lemma}
\newtheorem{proposition}[theorem]{Proposition}
\newtheorem{corollary}[theorem]{Corollary}
\theoremstyle{remark}
\newtheorem{remark}[theorem]{Remark}

\newcommand{\PP}{\mathscr P_p}
\newcommand{\DD}{\mathcal D}
\newcommand{\supp}{\operatorname{supp}}
\newcommand{\Isom}{\operatorname{Isom}}
\newcommand{\Atm}{\mathcal A}
\newcommand{\CC}{\mathcal C}
\newcommand{\Conf}{\operatorname{Conf}}
\newcommand{\InnC}{\operatorname{InnC}}
\newcommand{\dimH}{\operatorname{dim}_{\mathrm H}}

\title[Two-point measures and Wasserstein rigidity]{Two-point measures and isometric rigidity\\
of Wasserstein spaces}
\author{Mohammad Alattar, Mauricio Che and David Lenze}

\date{November 20, 2026}

\begin{document}

\begin{abstract}
Let $1<p<\infty$ and let $X$ be a geodesic Polish space; if $p=2$, assume in addition that $X$ admits no Euclidean metric factor. We prove that an isometry of the $L^p$-Wasserstein space over $X$ is induced by an isometry of $X$ if and only if it preserves the set of two-point measures.

We give three applications. For complete connected Riemannian manifolds without boundary, every Wasserstein isometry is the push-forward of a base isometry if and only if $p\neq 2$, or $p=2$ and the base admits no Euclidean metric factor. Furthermore, for compact finite-dimensional Alexandrov spaces with curvature bounded from below, every Wasserstein isometry is induced by a unique base isometry. Finally, for such spaces with a common lower curvature bound and uniform upper bounds on diameter and dimension, we also prove that equivariant Gromov--Hausdorff convergence of Wasserstein spaces is equivalent to that of the base spaces.
\end{abstract}
\maketitle

\section{Introduction}

Fix $1<p<\infty$ and let $X$ be a non-empty \emph{geodesic Polish
space}: a complete, separable metric space in which any two points
are joined by a curve whose image is isometric to a real interval. Write $\PP(X)$ for the space
of Borel probability measures with finite $p$-th moment, equipped
with the Wasserstein metric $W_p$.

Every base isometry $f\colon X\to X$ induces a Wasserstein isometry
by push-forward $f_\# \colon \PP(X)\rightarrow \PP(X)$. We call $\PP(X)$ \emph{isometrically rigid} if all of
its self-isometries arise in this way. The rigidity problem was initiated by Kloeckner~\cite{Klo10}; see the end of this introduction for a detailed summary of previous work.

The main contribution of this paper lies in reducing the rigidity problem to the preservation of two-point measures. More precisely, set
\[
 \Atm_2(X)=\{\mu\in\PP(X):|\supp\mu|=2\}.
\]

\begin{theorem}[Two-point reduction]\label{thm:reduction}
Let $1<p<\infty$ and let $X$ be a non-empty geodesic Polish space.
If $p=2$, also assume that $X$ admits no Euclidean metric factor. Then
for every isometry $\Phi:\PP(X)\to\PP(X)$, we have the following equivalence:
\[
 \Phi=f_\#\ \text{ for a base isometry }\ f
 \quad\Longleftrightarrow\quad
 \Phi(\Atm_2(X))=\Atm_2(X).
\]
In this case, the base isometry is unique.
\end{theorem}

We say that $X$ admits a \emph{non-trivial Euclidean metric factor} if
$X\cong\mathbb{E}^k\times_2Y$ for some $k\ge1$, where $\mathbb E^k$ denotes $k$-dimensional Euclidean space. The factor restriction at $p=2$ is essential:
barycentric rotations yield counterexamples on spaces admitting a Euclidean factor; see~\cite{Klo10,CGKS26} and Proposition~\ref{prop:euclidean} for the generality used here.

We record that geodesicity cannot be dropped from Theorem~\ref{thm:reduction} when $p>2$. On $\mathbb E$ with the
snowflake metric $d(x,y)=|x-y|^{2/p}$ (cf.~\cite[Section~2]{GTV22}),
\[
 W_{p,d}(\mu,\nu)=W_{2,|\cdot|}(\mu,\nu)^{2/p};
\]
and so the barycentric reflection~\cite{Klo10} of $(\mathscr P_2(\mathbb E),W_2)$ remains an isometry here. It preserves two-point measures, yet it is not the push-forward of any base isometry.

\subsection*{Proof strategy}
Assume that $\Phi:\PP(X) \to \PP(X)$ is an isometry that preserves $\Atm_2(X)$.  
The proof can be divided into four main steps; if $X$ is isometric to an interval, Theorem~\ref{thm:reduction} follows from known results. 

Firstly, in Section~\ref{sec:two-stratum}, we prove that the rectifiable components of $\Atm_2(X)$ coincide exactly with the
\emph{fixed-weight families} of measures
\[a\delta_x+(1-a)\delta_y,\] with $x\ne y$ and
$0<a\le\frac12$. The Dirac measures are the intersection of the
closures of any two distinct families and are therefore also preserved by isometries. Thus, $\Phi$ induces a base
isometry, and so after composing with the inverse of its push-forward, we may assume that $\Phi$ fixes the Dirac measures pointwise.

Secondly, also in Section~\ref{sec:two-stratum}, for $0<a<\frac12$, the closure of such a fixed-weight family, endowed with its intrinsic length metric, is isometric to a \emph{weighted Cartesian square}: the space $X^2$ equipped with
the weighted $\ell^p$-product metric
\[
 d_{a,p}\bigl((x,y),(u,v)\bigr)^p
 =a\,d(x,u)^p+(1-a)\,d(y,v)^p.
\]
The identification is via the map $(x,y)\mapsto a\delta_x+(1-a)\delta_y$,
where of course the diagonal corresponds to the Dirac measures.

Thirdly, building on previous work by Lytchak~\cite[Theorem~E]{Lyt26}
and Behrends~\cite{Beh76}, in Section~\ref{sec:products}, we prove a rigidity result
for these squares:
an isometry between two such squares fixing the diagonal
pointwise must preserve the weight and be the identity.

This rigidity result is the only step using the Euclidean-factor restriction at $p=2$. It forces $\Phi$ to fix every unequal-weight two-point measure; equal weights follow by continuity.

Finally, as we show right at the start in Section~\ref{sec:profiles}, a finitely supported measure is determined by its
distances to measures supported on at most two points. Hence, as we show in Section~\ref{sec:reduction},
$\Phi$ fixes every finitely supported measure, and density gives
$\Phi=\mathrm{id}$.

\subsection*{Applications}

Our first application extends the rigidity and support-preservation
results of Lenze~\cite{Len26} from quadratic Wasserstein spaces
over Riemannian manifolds to any $1<p<\infty$.

\begin{theorem}[Riemannian manifolds]\label{riem:application}
Let $1<p<\infty$, and let $M,N$ be complete connected smooth
Riemannian manifolds of finite dimension, without boundary. Every isometry
\[
 \Phi:(\PP(M),W_p)\longrightarrow(\PP(N),W_p)
\]
preserves every finite support cardinality, maps infinitely supported
measures to infinitely supported measures, and induces a unique
Riemannian isometry $f:M\to N$ through
$\Phi(\delta_x)=\delta_{f(x)}$.
If $p\ne2$, then $\Phi=f_\#$.
The same conclusion holds at $p=2$ if $M$ has no Euclidean metric factor.
\end{theorem}

The proof requires reading off the support cardinality from the dimension
of the \emph{inner tangent cone}: it equals $n\dim M$ at an $n$-point
measure and is infinite at infinite support
(Proposition~\ref{riem:recognition}).

Our second application concerns all compact finite-dimensional Alexandrov spaces with curvature bounded from below.

\begin{theorem}[Alexandrov spaces]\label{alex:application}
Let $1<p<\infty$, and let $X,Y$ be non-empty compact finite-dimensional Alexandrov spaces with curvature bounded from below. Every isometry
\[
 \Phi:(\PP(X),W_p)\longrightarrow(\PP(Y),W_p)
\]
is the push-forward $f_{\#}$ of a unique isometry $f\colon X\longrightarrow Y$.
\end{theorem}

In this setting, the results of Santos-Rodr\'iguez~\cite{SR22} already recover the Dirac
measures. At a regular point $x$, the tangent space of $\PP(X)$
at $\delta_x$ is a Wasserstein space over a Euclidean space, whose isometries
preserve two-point measures. We show that geodesics starting at $\delta_x$
transfer this property to all of $\PP(X)$.

Finally, we extend Alattar's result on equivariant Gromov--Hausdorff
convergence~\cite{alattar} to compact Alexandrov spaces under the uniform
bounds below. For a closed subgroup $G$ of $\Isom(X)$, write
$G^\#=\{g_\#:g\in G\}\subseteq\Isom(\PP(X))$. 

\begin{corollary}
\label{appl:equivariant-convergence-equivalence}

Fix $1<p<\infty$. Let $X_i$ and $X$ be compact Alexandrov spaces
with curvature bounded below by $k$, diameter at most $D$ and dimension
at most $n$. Let $H_i$ and $H$ be closed subgroups of $\Isom(\PP(X_i))$
and $\Isom(\PP(X))$, respectively. Then the following are equivalent.
\begin{enumerate}
    \item $(\PP(X_i),H_i)\rightarrow_{eGH}(\PP(X),H)$.
    \item There exist unique closed subgroups $G_i$ of $\Isom(X_i)$ and $G$ of $\Isom(X)$
    with $G_i^\#=H_i$ and $G^\#=H$, and $(X_i,G_i)\rightarrow_{eGH}(X,G)$.
\end{enumerate}
\end{corollary}

\subsection*{Relation to previous work}

Kloeckner~\cite{Klo10} classified the isometries of quadratic
Wasserstein spaces over Euclidean spaces. In every positive
dimension these spaces admit \emph{barycentric rotations}, including reflections, that
preserve the shape of each measure without being induced by base
isometries. On the line there is also a flow of \emph{exotic}
isometries that do not preserve shapes.

Bertrand--Kloeckner~\cite{BK16} established rigidity at $p=2$ for
locally compact, negatively curved, geodesically complete Hadamard spaces, including
Hadamard manifolds of strictly negative sectional curvature and
locally compact geodesically complete metric trees other than the line.
Santos-Rodr\'iguez~\cite{SR22} proved rigidity for closed manifolds
of strictly positive sectional curvature at $p=2$ and for compact
rank-one symmetric spaces at every $1<p<\infty$.

Geh\'er--Titkos--Virosztek~\cite{GTV20,GTV22,geher-tamas-tori-spheres} established
rigidity for separable real Hilbert spaces whenever $p\ne2$, and
for compact intervals, standard flat tori and round spheres whenever
$1<p<\infty$. Further results for normed spaces were obtained
in~\cite{BKTV25,BSTV26smooth}.

Che--Galaz-Garc\'ia--Kerin--Santos-Rodr\'iguez~\cite{CGKS26}
showed that a non-trivial Hilbert factor with proper complementary
factor prevents rigidity at $p=2$.

Recently Lenze~\cite{Len26} gave the complete Riemannian
characterization at $p=2$: rigidity holds precisely in the absence
of a Euclidean metric factor. His proof also \emph{explained} for the first time the special
role of Euclidean factors through de Rham's decomposition theorem (here using the non-simply connected form of
Eschenburg--Heintze~\cite{EH98}).

Our diagonal-rigidity argument extends this decomposition approach
to geodesic Polish spaces. It rests on a compatibility theorem for
$\ell^p$-product decompositions
(Theorem~\ref{thm:product-compatibility}).
For $p=2$, the required compatibility actually follows from Lytchak's recent
generalization of de Rham's theorem to metric spaces
\cite[Theorem~E]{Lyt26}. For $p\ne2$, we use the
maximal-affine-subset method developed by
Foertsch--Lytchak~\cite[Sections~3--4]{FL08} and Behrends'
theory of $L^p$-projections~\cite{Beh76}.

Lenze's inner-cone method also motivates our arguments for atomic
recognition. Lemma~\ref{lem:profile} extends a calculation of
Geh\'er--Titkos--Virosztek~\cite[Lemma~3.17]{GTV22}.

In a complementary direction,
Balogh--Str\"oher--Titkos--Virosztek~\cite[Theorem~1.1]{BSTV26}
proved that, for each fixed $p\ge1$, isometric rigidity of
$\PP(X)$ is generic among compact metric spaces in the
Gromov--Hausdorff topology. Studying the relationship between  the (equivariant) Gromov--Hausdorff topology and isometric rigidity was initiated in \cite{alattar}.

\subsection*{Organization}

Sections~\ref{sec:profiles}--\ref{sec:reduction} establish the
two-point reduction. We first show that every finitely supported
measure is determined by its distances to measures supported on
at most two points. We then study the geometry of the
fixed-weight families and establish diagonal rigidity for
weighted Cartesian squares. Section~\ref{sec:atomic-tools}
collects some common tools used for the subsequent applications.
Sections~\ref{riem:section} and \ref{alex:section}
treat the two rigidity applications.
Section~\ref{sec:equivariant} proves Corollary~\ref{appl:equivariant-convergence-equivalence}
on equivariant Gromov--Hausdorff convergence in Alexandrov spaces.

\section{Preliminaries}\label{sec:preliminaries}

We briefly recall some definitions and conventions. Throughout the paper, an \emph{isometry} is a surjective
distance-preserving map between metric spaces. An \emph{isometric embedding} is a
distance-preserving map that need not be surjective. Let $(X,d)$ be a metric space. A \emph{constant-speed geodesic} $\gamma:I \to X$, with $I$ an interval, is a curve for which there exists $\lambda\geq0$ such that $d(\gamma(t),\gamma(s))=\lambda|s-t|$ for all $t,s\in I$. We allow constant geodesics. If $\lambda=1$, the curve is called a \emph{unit-speed geodesic}; if the interval is compact, it is called a \emph{geodesic segment}. If any two points in $X$ can be joined as endpoints of such a segment, the space is called a \emph{geodesic metric space}. As mentioned at the very beginning of this paper, a \emph{Polish} space is a complete and separable metric space.  

Also, recall that the \textit{intrinsic length distance} of a subset of a metric space is given by taking the infimum of lengths of curves within the subset. Its \emph{rectifiable components} are classes of points joined by such finite-length curves. Both constructions are purely metric and so preserved by isometries of the ambient space.

From now on, we retain the standing assumptions that $1<p<\infty$ and that
$(X,d)$ is a non-empty geodesic Polish space unless otherwise stated.

For two metric spaces $(A,d_A)$ and $(B,d_B)$, we write $A\times_p B$ for the Cartesian product equipped with the \emph{$\ell^p$-product distance}
\[
 d_{A\times_p B}\bigl((a,b),(a',b')\bigr)^p
 =d_A(a,a')^p+d_B(b,b')^p,
\]
and $\ell_p^n$ for $\mathbb R^n$ with its usual $\ell^p$ norm.
We write $\mathbb{E}^n$ for the $n$-dimensional Euclidean space and
$\mathbb{E}=\mathbb{E}^1$ for the Euclidean line.

\subsection{Wasserstein spaces and atomic measures}
\label{subsec:wasserstein}

The \emph{$L^p$-Wasserstein space} over $X$, denoted $\PP(X)$,
is the set of Borel probability measures $\mu$ on $X$ satisfying
the \emph{finite $p$-th moment condition}
\[
 \int_X d(o,x)^p\,d\mu(x)<\infty
\]
for some, hence every, $o\in X$. We endow $\PP(X)$ with the
\emph{$L^p$-Wasserstein metric} $W_p$, defined by
\begin{equation}\label{eq:w_p distance}
 W_p(\mu,\nu)
 =\left(\min_{\pi\in\Pi(\mu,\nu)}
   \int_{X\times X}d(x,y)^p\,d\pi(x,y)\right)^{1/p}.
\end{equation}
Here $\Pi(\mu,\nu)$ denotes the set of all \emph{couplings}
(or \emph{transport plans}) between $\mu$ and $\nu$.
A coupling $\pi$ is a Borel probability measure on $X\times X$
whose marginals are $\mu$ and $\nu$. That is, for any Borel subsets $A,B\subseteq X$,
\[
 \begin{aligned}
 ((\operatorname{pr}_1)_\#\pi)(A)&=\pi(A\times X)=\mu(A),\\
 ((\operatorname{pr}_2)_\#\pi)(B)&=\pi(X\times B)=\nu(B).
 \end{aligned}
\]
Here
$\operatorname{pr}_1(x,y)=x$ and $\operatorname{pr}_2(x,y)=y$
are the canonical projections from $X^2=X\times X$ onto its two factors.
Since $X$ is Polish, the minimum in \eqref{eq:w_p distance} is attained, $(\PP(X),W_p)$ is
Polish, and $W_p$-convergence implies weak convergence
\cite[Theorems~4.1, 6.9 and 6.18]{Vil09}. Geodesicity of $X$ also gives
geodesicity of $\PP(X)$ by \cite[Proposition~1]{Lis07}.

We set up some notation and record a few important facts about Wasserstein spaces: 
\begin{itemize}
	\item The map
\[
 X\longrightarrow\PP(X),\qquad x\longmapsto\delta_x,
\]
is an isometric embedding, called the \emph{Dirac embedding};
see \cite[Example~6.3]{Vil09}.
Its image, the set of Dirac measures on $X$, is denoted by $\DD(X)$.
\item More generally,
for $n\ge1$, write
\[
 \Atm_n(X)=\{\mu\in\PP(X):|\supp\mu|=n\},
 \quad
 \CC_n(X)=\{\mu\in\PP(X):|\supp\mu|\le n\},
\]
and put $\CC_0(X)=\varnothing$. Thus
$\DD(X)=\CC_1(X)$ and
$\Atm_n(X)=\CC_n(X)\setminus\CC_{n-1}(X)$.
\item A base isometry $f:X\to Y$ induces a
Wasserstein isometry by push-forward:
\[
 f_\#:\PP(X)\longrightarrow\PP(Y).
\]
The map $(f\times f)(x,y)=(f(x),f(y))$ transports couplings bijectively and preserves
their costs \cite[Section~1.3]{GTV20}.
\item Finitely supported probability measures are dense in $\PP(X)$
by \cite[Theorem~6.18 and its proof]{Vil09}.
\item Each $\CC_n(X)$ is closed in $W_p$, since any $n+1$ disjoint open
balls of positive mass for a limit measure also have positive mass for
all sufficiently late terms by the Portmanteau theorem~\cite[Theorem~2.1(iv)]{Bil99}.

\end{itemize}

\subsection{Wasserstein geodesics}\label{subsec:wasserstein-geodesics}

We recall the dynamical representation of Wasserstein geodesics;
see \cite[Theorem~6]{Lis07}. Let $\operatorname{Geo}(X)$ be the
space of constant-speed minimizing geodesics
$\gamma:[0,1]\to X$, equipped with the compact-open topology, and let
\[
 e_t:\operatorname{Geo}(X)\longrightarrow X,
 \qquad e_t(\gamma)=\gamma(t)
\]
be time evaluation.

Every constant-speed $W_p$-geodesic $(\mu_t)_{0\le t\le1}$
admits a \emph{dynamical optimal plan}: a Borel probability
measure $\Lambda$ on $\operatorname{Geo}(X)$ such that
\[
 \mu_t=(e_t)_\#\Lambda,\qquad
 (e_0,e_1)_\#\Lambda\in\Pi(\mu_0,\mu_1)
 \quad\text{is optimal}.
\]

Conversely, every such plan defines a constant-speed
Wasserstein geodesic. Restricting the trajectories to any
subinterval $[s,t]\subset[0,1]$ gives an optimal coupling
$(e_s,e_t)_\#\Lambda\in \Pi(\mu_s,\mu_t)$.

The support of an optimal transport plan is $d^p$-cyclically
monotone \cite[Theorem~5.10(ii)]{Vil09}. In particular, any two pairs $(x,y),(x',y')$ in
its support satisfy
\begin{equation}\label{prelim:two-cycle}
 d(x,y)^p+d(x',y')^p
 \le d(x,y')^p+d(x',y)^p.
\end{equation}

\section{Determination by two-point measures}\label{sec:profiles}

In this section we show the following result that will be instrumental in the proof of Theorem~\ref{thm:reduction}.

\begin{proposition}[Two-point determination]\label{prop:determination}
Let $X$ be a geodesic Polish space, $\mu\in\PP(X)$ finitely supported,
and $\nu\in\PP(X)$. If $W_p(\mu,\eta)=W_p(\nu,\eta)$ for every
$\eta\in\CC_2(X)$, then $\mu=\nu$. In particular, an isometric self-embedding of $\PP(X)$
fixing $\CC_2(X)$ pointwise is the identity.
\end{proposition}

We need the following notation. For $x,y\in X$ and $t\in[0,1]$, define
\[
 q_t(y,x) = t\delta_y+(1-t)\delta_x,\quad
 F_\mu^{x,y}(t)=W_p(\mu,q_t(y,x))^p,\quad
 h_{x,y}(z)=d(z,y)^p-d(z,x)^p.
\]

\begin{lemma}\label{lem:profile}
Let $X$ be a Polish metric space and fix $x,y\in X$.
For $\mu\in\PP(X)$ and $r\in\mathbb R$,
\begin{equation}\label{eq:profile}
 \operatorname*{argmin}_{t\in[0,1]}(F_\mu^{x,y}(t)-rt)
 = [\mu\{h_{x,y}<r\},\mu\{h_{x,y}\le r\}].
\end{equation}
Thus the restriction $W_p(\mu,\cdot)|_{\CC_2(X)}$ determines
the measures $(h_{x,y})_\#\mu$.
\end{lemma}

\begin{proof}
For each $t$, an optimal coupling exists by Section~\ref{subsec:wasserstein}.
Let $\pi_{x,y}(t)$ be a coupling between $\mu$ and $q_t(y,x)$. Then
\[
\pi_{x,y}(t) = (1-t)\mu_x\otimes \delta_x + t \mu_y\otimes \delta_y
\]
for some measures $\mu_x,\mu_y\in \PP(X)$ such that $\mu  = (1-t) \mu_x + t\mu_y$. Thus,
\begin{align*}
F_{\mu}^{x,y}(t) &= \min_{\substack{\mu_x,\mu_y\in\PP(X)\\(1-t)\mu_x+t\mu_y  = \mu}}\left\{(1-t)\int d(z,x)^p\, d\mu_x(z)+t\int d(z,y)^p\, d\mu_y(z) \right\}\\
&= \min_{\substack{\mu_x,\mu_y\in\PP(X)\\(1-t)\mu_x+t\mu_y  = \mu}}\left\{\int d(z,x)^p\, d\mu(z)+t\int \bigl(d(z,y)^p-d(z,x)^p\bigr)\, d\mu_y(z) \right\}\\
&= \int d(z,x)^p\, d\mu(z)+\min_{\substack{0\le\eta\le\mu\\\eta(X)=t}}\left\{\int h_{x,y}(z)\, d\eta(z) \right\}
\end{align*}
where the last equation follows from letting $\eta = t\mu_y$. Therefore, given $r\in\mathbb{R}$,
\begin{align*}
F_\mu^{x,y}(t)-rt &= \int d(z,x)^p\, d\mu(z)+\min_{\substack{0\le\eta\le\mu\\\eta(X)=t}}\left\{\int (h_{x,y}(z)-r)\, d\eta(z)\right\} \\
&= \int d(z,x)^p\, d\mu(z)\\
&\quad+\min_{\substack{0\le\eta\le\mu\\\eta(X)=t}}\left\{\int_{\{h_{x,y}>r\}} (h_{x,y}(z)-r)\, d\eta(z)+ \int_{\{h_{x,y}\le r\}} (h_{x,y}(z)-r)\, d\eta(z) \right\}.
\end{align*}
As a consequence, if $t \in (\mu(\{h_{x,y}\le r\}),1]$, then for any Borel measure $\eta$ such that $0\le\eta\leq\mu$ and $\eta(X)=t$, we have $\eta(\{h_{x,y}>r\})>0$. Therefore, for any such $\eta$, if $t_0=\eta(\{h_{x,y}\le r\})$ and $\eta' = \eta|_{\{h_{x,y}\le r\}}$, then $0\leq \eta'\leq \eta\leq \mu$ and $\eta'(X) = t_0 \leq \mu(\{h_{x,y}\le r\})$. Moreover,
\[
\int_{\{h_{x,y}>r\}} (h_{x,y}(z)-r)\, d\eta'(z)  = 0 < \int_{\{h_{x,y}>r\}} (h_{x,y}(z)-r)\, d\eta(z).
\]
Taking $\eta$ to be a minimizer at mass $t$, it follows that
\[
\operatorname*{argmin}_{t\in[0,1]}(F_\mu^{x,y}(t)-rt) = \operatorname*{argmin}_{t\in[0,\mu(\{h_{x,y}\le r\})]}(F_\mu^{x,y}(t)-rt).
\]

On the other hand, if $t\in [0,\mu(\{h_{x,y}< r\}))$ then we can consider $\eta = \mu|_{\{h_{x,y}< r\}}$, which clearly satisfies $0\le \eta\le \mu$, $\eta(X) = \mu(\{h_{x,y}< r\})$. Moreover, for any measure $\eta'$ with $0\leq \eta'\leq \mu$ and $\eta'(X) = t$,
\[
\int_{\{h_{x,y}>r\}} (h_{x,y}(z)-r)\, d\eta(z)  = 0 \le \int_{\{h_{x,y}>r\}} (h_{x,y}(z)-r)\, d\eta'(z)
\]
and
\[
\int_{\{h_{x,y}\le r\}} (h_{x,y}(z)-r)\,d\eta(z)
<
\int_{\{h_{x,y}\le r\}} (h_{x,y}(z)-r)\,d\eta'(z).
\]
The inequality is strict because the positive measure $\mu-\eta'$
has positive mass on $\{h_{x,y}<r\}$, where $r-h_{x,y}>0$.

Taking $\eta'$ to be a minimizer at mass $t$, we conclude that
\[
\operatorname*{argmin}_{t\in[0,1]}(F_\mu^{x,y}(t)-rt) = \operatorname*{argmin}_{t\in [\mu(\{h_{x,y}<r\}),\mu(\{h_{x,y}\le r\})]}(F_\mu^{x,y}(t)-rt).
\]
For the reverse inclusion, put
$m_-=\mu(\{h_{x,y}<r\})$ and $m_+=\mu(\{h_{x,y}\le r\})$.
Given $t\in[m_-,m_+]$, choose $\theta\in[0,1]$ with
$t=m_-+\theta(m_+-m_-)$ and set
\[
\eta_t=\mu|_{\{h_{x,y}<r\}}+\theta\mu|_{\{h_{x,y}=r\}}.
\]
Then $\eta_t(X)=t$, and for every $0\le\xi\le\mu$,
\[
\int(h_{x,y}-r)\,d\xi
\ge \int_{\{h_{x,y}<r\}}(h_{x,y}-r)\,d\mu
=\int(h_{x,y}-r)\,d\eta_t.
\]
Thus every $t$ in the displayed interval is minimizing. Its right endpoint is the value at $r$
of the distribution function of $(h_{x,y})_\#\mu$.
\end{proof}

\begin{lemma}\label{lem:separation}
If $X$ is geodesic, $u,v\in X$ and $c\ne0$, the level set
$\{h_{v,u}=c\}$ is closed with empty interior.
For every finite $S\subset X$ and $z\notin S$, there is $y$
with $h_{z,y}(z)\notin h_{z,y}(S)$.
\end{lemma}

\begin{proof}
By interchanging $u,v$ if necessary, we may assume that $c>0$. Let $y\in \{h_{v,u} = c\}$ and set $A:=d(u,y)>d(v,y)=:B$. Let $\gamma\colon [0,A]\to X$ be an arclength-parametrized geodesic from $y$ to $u$. For any $0<s<B$, we have 
\begin{equation}\label{eq:empty-interior}
h_{v,u}(\gamma_s) = d(u,\gamma_s)^p-d(v,\gamma_s)^p\le(A-s)^p-(B-s)^p<A^p-B^p = c,
\end{equation}
where the non-strict inequality follows by the triangle inequality and the strict inequality follows by the easily checked fact that the map $[s,\infty)\ni t\mapsto t^p-(t-s)^p$ is strictly increasing for fixed $s>0$ and $p>1$. If $B=0$, then for $0<s<A$ we instead have
\[
h_{v,u}(\gamma_s) = (A-s)^p-s^p<A^p = c.
\]
Thus, in any case, $\{h_{v,u}=c\}$ has empty interior. Furthermore, $\{h_{v,u}=c\}$ is closed by continuity of $h_{v,u}$.

Finally, if $S\subset X$ is finite, $z\not\in S$ and $y\in X$ is arbitrary, then $h_{z,y}(z)\in h_{z,y}(S)$ if and only if
\[
h_{z,w}(y) = d(w,y)^p - d(z,y)^p = d(w,z)^p>0  
\]
for some $w\in S$. This would imply $y\in \bigcup_{w\in S}\{h_{z,w} = d(w,z)^p\}$. The last claim of the lemma follows by observing that $X$ cannot be covered by the finitely many sets $\{h_{z,w} = d(w,z)^p\}$, $w\in S$, because their complements are open and dense, and a finite intersection of open dense subsets of the non-empty space $X$ is dense and hence non-empty.
\end{proof}

\begin{proof}[Proof of Proposition~\ref{prop:determination}]
Put $S=\supp\mu$. Lemma~\ref{lem:profile} implies
\begin{equation}\label{eq:equality-of-laws}
(h_{x,y})_{\#}\mu=(h_{x,y})_{\#}\nu
\end{equation}
for all $x,y\in X$. In particular, each closed set $h_{x,y}^{-1}(h_{x,y}(S))$ has full $\nu$-measure and contains $\supp\nu$.
On the other hand, Lemma~\ref{lem:separation} implies that every point $z\not\in S$
is outside of at least one set of the form $h_{z,y}^{-1}(h_{z,y}(S))$, $y\in X$. Therefore, $\supp\nu\subseteq S$.

Now, for each $z\in S$, choose $y\in X$ such that $h_{z,y}(z)\not\in h_{z,y}(S\setminus\{z\})$, which exists again by Lemma~\ref{lem:separation}. By \eqref{eq:equality-of-laws}, we have
\[
\mu(\{z\})
=((h_{z,y})_{\#}\mu)(\{h_{z,y}(z)\})
=((h_{z,y})_{\#}\nu)(\{h_{z,y}(z)\})
=\nu(\{z\}).
\]
Thus, $\mu=\nu$.

Finally, if $\Phi$ is a self-embedding of $\PP(X)$ fixing $\CC_2(X)$ pointwise, apply the previous argument to each finitely supported measure $\mu$ and its image $\Phi(\mu)$ to obtain that $\Phi(\mu) = \mu$. Then use density to conclude that $\Phi$ is the identity.
\end{proof}

\section{An intrinsic decomposition of the two-point stratum}\label{sec:two-stratum}

For $0<a<1$, equip $X^2$ with the metric
\begin{equation}\label{eq:weighted-cartesian-square}
 d_{a,p}((x,y),(u,v))^p=a\,d(x,u)^p+(1-a)d(y,v)^p.
\end{equation}
In other words, $d_{a,p}$ is precisely the $\ell^p$-product metric $$(\sqrt[p]{a}\,d)\times_p(\sqrt[p]{1-a}\,d)$$ on the set-product $X\times X$. We call $(X^2,d_{a,p})$ a \textit{weighted Cartesian square}.

For $0<a\le\frac12$, write
\begin{equation}\label{eq:fixed-weight family}
 q_a(x,y)=a\delta_x+(1-a)\delta_y,\qquad
 E_a=q_a(X^2),\qquad E_a^*=E_a\cap\Atm_2(X).
\end{equation}
We call $E_a^*$ a \textit{fixed-weight family} in $\Atm_2(X)$.

For every fixed $0<a\le\frac12$, the set $E_a$ is closed in $\PP(X)$.
Indeed, suppose that $\mu_n=q_a(x_n,y_n)\to\mu$ in $W_p$. The sequence
converges weakly and is therefore uniformly tight on the Polish space $X$
\cite[Theorem~5.2]{Bil99}. Choose a compact $K\subset X$ with
$\mu_n(X\setminus K)<a$ for all $n$. Both $x_n$ and $y_n$ belong to $K$,
so a subsequence of $(x_n,y_n)$ converges to some $(x,y)\in K^2$.
Along this subsequence $\mu_n$ converges weakly to $q_a(x,y)$,
hence $\mu=q_a(x,y)\in E_a$.

On the other hand, for $a<\frac12$, the smaller mass labels the first coordinate,
so $q_a$ is injective even at collisions. Here, a \textit{collision} means $x=y$. In that case $q_a(x,x)=\delta_x$,
and the Dirac measure uniquely determines the pair $(x,x)$.
Together with the unequal-mass labelling off the diagonal, this proves
injectivity on all of $X^2$. Actually, for $0<a<\tfrac12$, the intrinsic length metric on $E_a$
recovers the weighted square $(X^2,d_{a,p})$, as we now prove.

\begin{proposition}
\label{lem:weighted-square}
Let $X$ be a geodesic Polish space and $0<a<\frac12$.
The map $q_a$ is a bi-Lipschitz bijection from $(X^2,d_{a,p})$ onto the closed set $E_a$
with its restricted Wasserstein metric, and an isometry onto
$E_a$ with its intrinsic length metric.
\end{proposition}

\begin{proof}
Given $(x,y),(u,v)\in X^2$, every coupling $\pi$ between $q_a(x,y)$ and $q_a(u,v)$ can be represented by a matrix of the form
$\left(\begin{smallmatrix}a-t&t\\t&1-a-t\end{smallmatrix}\right)$,
$0\le t\le a$, where the $(i,j)$-th entry represents the mass that $\pi$ transports between the $i$-th coordinate of $(x,y)$ and the $j$-th coordinate of $(u,v)$, $i,j=1,2$. When coordinates coincide, we split the mass between the corresponding labels; the representing matrix need not be unique. The cost of such a coupling is affine in $t$, which implies
\begin{align*}
& W_p(q_a(x,y),q_a(u,v))^p=\min\{D_0,D_1\}, \, \text{ where}\\
& D_0=a\,d(x,u)^p+(1-a)d(y,v)^p =d_{a,p}((x,y),(u,v))^p,\\
& D_1=a\,d(x,v)^p+a\,d(y,u)^p+(1-2a)d(y,v)^p.
\end{align*}
By the triangle inequality along $x,v,y,u$, we obtain $D_0\le K_{a,p}D_1$, where
\[
 K_{a,p}=\max\{3^{p-1},(3^{p-1}a+1-a)/(1-2a)\}>0.
\]
Thus 
\begin{equation}\label{eq:bilip-equivalence}
K_{a,p}^{-1}d_{a,p}^p\le W_p^p\le d_{a,p}^p.
\end{equation}
The closedness of $E_a$ was proved above.

Now we show the last claim. For a fixed $(x,y)$ with $x\ne y$, $D_0\to0$ as $(u,v)\to(x,y)$, while $D_1\to2a\,d(x,y)^p>0$.
Whence \[W_p(q_a(x,y),q_a(u,v))=d_{a,p}((x,y),(u,v))\] for all $(u,v)$ sufficiently close to $(x,y)$.
When $x=y$, the equality holds for every $(u,v)$.
Let $\gamma:[0,1]\to E_a$ be a continuous curve and let
$\eta=q_a^{-1}\circ\gamma$, which is continuous by the bi-Lipschitz
estimate. Write $\mathcal P$ for the set of partitions
$P=\{0=t_0<\cdots<t_n=1\}$, and let $\mathcal P_\gamma$ consist of
those partitions for which
\[
W_p\bigl(\gamma(t_{i-1}),\gamma(t_i)\bigr)
=d_{a,p}\bigl(\eta(t_{i-1}),\eta(t_i)\bigr)
\qquad\text{for every }i=1,\ldots,n.
\]

The main point is to show that every partition has a refinement in $\mathcal P_\gamma$.
Consider a subinterval $I$ of the partition. If $\eta(t)$ lies on the
diagonal for some $t\in I$, include one such $t$ as a partition point.
Each resulting new subinterval of $I$ in the partition has such a $t$ as an endpoint, so the two
distances agree on this increment.

If $\eta$ avoids the diagonal on $I$, then
\[
F(s,t):=D_1(\eta(s),\eta(t))-D_0(\eta(s),\eta(t))
\]
is continuous on $I\times I$ and satisfies $F(t,t)>0$ for every
$t\in I$. By compactness, there is a $\delta>0$ such that $F(s,t)>0$
whenever $s,t\in I$ and $|s-t|<\delta$. Subdividing $I$ into
intervals of width less than $\delta$ therefore gives equality on
each increment. Applying this construction to every interval of the
original partition proves the claim.

Since refining a partition can only increase its sum, we obtain
\begin{align*}
L_{W_p}(\gamma)
&=\sup_{P\in\mathcal P}
  \sum_{i=1}^{n} W_p\bigl(\gamma(t_{i-1}),\gamma(t_i)\bigr)\\
&=\sup_{P\in\mathcal P_\gamma}
  \sum_{i=1}^{n} W_p\bigl(\gamma(t_{i-1}),\gamma(t_i)\bigr)\\
&=\sup_{P\in\mathcal P_\gamma}
  \sum_{i=1}^{n} d_{a,p}\bigl(\eta(t_{i-1}),\eta(t_i)\bigr)\\
&=\sup_{P\in\mathcal P}
  \sum_{i=1}^{n} d_{a,p}\bigl(\eta(t_{i-1}),\eta(t_i)\bigr)
 =L_{d_{a,p}}(\eta).
\end{align*}
As $\gamma$ ranges over all continuous curves in $E_a$ from $q_a(x,y)$
to $q_a(u,v)$, $\eta$ ranges over all continuous curves in
$X^2$ from $(x,y)$ to $(u,v)$. Hence
\[
d_{L_{W_p},E_a}\bigl(q_a(x,y),q_a(u,v)\bigr)
=\inf_\gamma L_{W_p}(\gamma)
=\inf_\eta L_{d_{a,p}}(\eta)
=d_{a,p}\bigl((x,y),(u,v)\bigr),
\]
where the last equality follows because $d_{a,p}$ is intrinsic (see, for example, \cite[Proposition~2.6.6]{Pap14}).
\end{proof}

When $X$ is not isometric to a real interval, it turns out that the
fixed-weight families $E_a^*$ are exactly the rectifiable components
of $\Atm_2(X)$, and we can recover the set of Dirac measures by pairwise intersecting the closures of these rectifiable components. More precisely, we prove the following.

\begin{proposition}[Rectifiable components and Dirac measures]
\label{lem:components}
Let $X$ be a non-trivial geodesic Polish space
that is not isometric to an interval in $\mathbb{E}$. Then, along each rectifiable path in $\Atm_2(X)$ the atomic
weights are locally constant when the locations are labelled continuously. Moreover, the rectifiable components of $\Atm_2(X)$ are precisely
$E_a^*$, $0<a\le\frac12$, and
for any distinct $a,b\in(0,\tfrac12]$,
\begin{equation}\label{eq:dirac-intersection}
 \DD(X)=\overline{E_a^*}^{\,W_p}\cap\overline{E_b^*}^{\,W_p}
       =E_a\cap E_b.
\end{equation}
Equivalently, $\DD(X)$ is the intersection of the ambient closures
of any two distinct rectifiable components of $\Atm_2(X)$.
In particular, every isometry of $\PP(X)$ preserving
$\Atm_2(X)$ preserves $\DD(X)$ as well.
\end{proposition}

Note that a continuous path can still change weights, as Figure~\ref{fig:weight-book} and Remark~\ref{rem:continuous-weight-paths} illustrate. 

\begin{lemma}\label{lem:configurations}
If a non-empty geodesic Polish space $X$ is not isometric
to an interval in $\mathbb{E}$, then
\[
 \Conf_2(X)=\{(x,y)\in X^2:x\ne y\}
\]
is rectifiably path connected, when endowed with any of the metrics $d_{a,p}$.
\end{lemma}

\begin{proof}
By \cite[Theorem~1.11]{KTs21}, since $X$ is not isometric to an
interval, either $X$ is a metric circle or it contains a tripod
consisting of three non-constant geodesic segments meeting only at a
common endpoint. In either case, there are distinct points $a,b$
such that $(a,b)$ can be joined to $(b,a)$ without intersecting the
diagonal. On a circle, take antipodal points $a$ and $b$ and rotate
both coordinates through half a turn in the same direction, moving
$a$ to $b$ and $b$ to $a$ while avoiding the diagonal in
$S^1\times S^1$. For a tripod with endpoints labelled $a,b,c$, first
move the first coordinate from $a$ to $c$, avoiding $b$, then the
second coordinate from $b$ to $a$, avoiding $c$, and finally the
first from $c$ to $b$, avoiding $a$. Each move follows the arms from
one endpoint to the centre and from there to the desired endpoint,
avoiding the third. Thus we have again moved $(a,b)$ to $(b,a)$
without intersecting the diagonal. All these paths are rectifiable with respect to the product metric in $X^2$ (and by bi-Lipschitz equivalence, with respect to any $d_{a,p}$).
Figure~\ref{fig:tripod-exchange} shows the three moves.

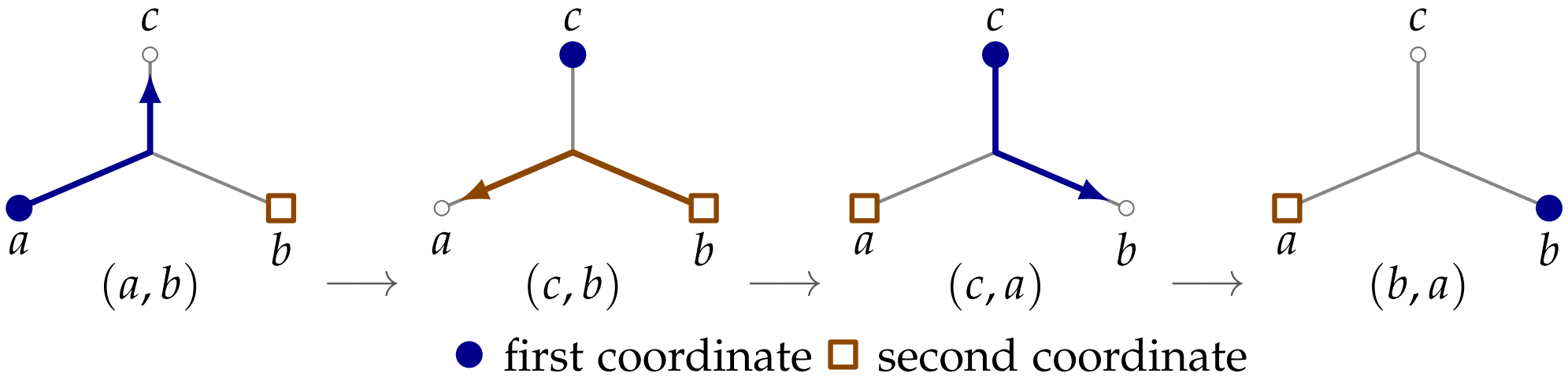
\begin{figure}[htbp]
\centering
\begin{tikzpicture}[
  x=1cm, y=1cm, font=\small, line cap=round, line join=round,
  arm/.style={draw=black!48, line width=0.8pt},
  site/.style={circle, draw=black!55, fill=white, inner sep=0pt,
    minimum size=3.5pt},
  first/.style={circle, draw=blue!55!black, fill=blue!55!black,
    inner sep=0pt, minimum size=6pt},
  second/.style={rectangle, draw=orange!55!black, fill=white,
    line width=1.2pt, inner sep=0pt, minimum size=6pt},
  move/.style={-latex, line width=1.45pt, shorten >=4.4pt}
]
  \foreach \offset/\firstpos/\secondpos/\step in
    {0/a/b/0,3.55/c/b/1,7.10/c/a/2,10.65/b/a/3} {
    \begin{scope}[xshift=\offset cm]
      \coordinate (a) at (-1.10,-0.47);
      \coordinate (b) at ( 1.10,-0.47);
      \coordinate (c) at (0,0.82);
      \coordinate (o) at (0,0);
      \draw[arm] (a)--(o)--(b) (o)--(c);
      \ifcase\step
        \draw[move,blue!55!black] (a)--(o)--(c);
      \or
        \draw[move,orange!55!black] (b)--(o)--(a);
      \or
        \draw[move,blue!55!black] (c)--(o)--(b);
      \fi
      \foreach \tip in {a,b,c} \node[site] at (\tip) {};
      \node[first] at (\firstpos) {};
      \node[second] at (\secondpos) {};
      \node[below=1.5pt] at (a) {$a$};
      \node[below=1.5pt] at (b) {$b$};
      \node[above=1.5pt] at (c) {$c$};
      \node at (0,-1.13) {$(\firstpos,\secondpos)$};
    \end{scope}
  }
  \foreach \mid in {1.775,5.325,8.875}
    \node[text=black!65] at (\mid,-1.13) {$\longrightarrow$};

  \node[first] at (2.68,-1.70) {};
  \node[anchor=west] at (2.82,-1.70) {first coordinate};
  \node[second] at (5.82,-1.70) {};
  \node[anchor=west] at (5.96,-1.70) {second coordinate};
\end{tikzpicture}
\caption{Exchanging the coordinates on a tripod. The first coordinate
waits at $c$ while the second moves from $b$ to $a$.}
\label{fig:tripod-exchange}
\end{figure}

It only remains to join any $(x,y)\in\Conf_2(X)$ to either $(a,b)$
or $(b,a)$. If neither coordinate is at $a$, choose a geodesic from $x$ to $a$.
If it avoids $y$, move the coordinate at $x$ along it. Otherwise,
move the coordinate at $y$ to $a$ along its terminal segment.
Thus one coordinate is at $a$ and the other is at some $z\ne a$.
If $z\ne b$, choose a geodesic from $z$ to $b$. If it avoids $a$,
move the coordinate at $z$ to $b$. Otherwise, first move the
coordinate at $a$ to $b$ along its terminal segment, then move the
coordinate at $z$ to $a$ along its initial segment.
Each move avoids the stationary coordinate and has finite length.
The resulting configuration is one of the two orderings of $a,b$,
which are joined by the exchange path above.
\end{proof}

See Eilenberg~\cite[Theorem~I]{Eil41} for the related topological
result that a connected space $X$ with at least two points is weakly
orderable if and only if its deleted square $\Conf_2(X)$ is disconnected.

\begin{proof}[Proof of Proposition~\ref{lem:components}]
Let $(\mu_t)_{t\in[0,L]}$ be a rectifiable path in $\Atm_2(X)$ parametrized by arc length.
Fix $t_0\in[0,L]$ and disjoint open balls $B_1,B_2$, each
containing one atom of $\mu_{t_0}$, separated by a distance
$\eta>0$. There is a relatively open interval $I\subset[0,L]$
containing $t_0$ such that each $B_i$ contains one atom of
$\mu_r$ for every $r\in I$. Indeed, Wasserstein convergence
implies weak convergence, which gives $\mu_r(B_i)>0$ for all
$r$ sufficiently close to $t_0$; each measure has exactly two atoms.

Let $m_i(r)=\mu_r(B_i)$, $i=1,2$. For any $s,t\in I$ and any
optimal transport plan $\pi$ between $\mu_t$ and $\mu_s$, we have
\[
\pi(B_i\times B_i) \leq  \min\{m_i(t),m_i(s)\},\qquad i=1,2,
\]
which implies
\begin{align*}
\pi(B_i\times B_j) &= m_i(t) - \pi(B_i\times B_i) \geq m_i(t) - \min\{m_i(t),m_i(s)\},\\
\pi(B_j\times B_i) &= m_i(s) - \pi(B_i\times B_i) \geq m_i(s) - \min\{m_i(t),m_i(s)\},
\end{align*}
for $i\neq j$. Therefore,
\[
\pi(B_1\times B_2\cup B_2\times B_1) \geq |m_i(t)-m_i(s)| 
\]
and since $B_{1}$ and $B_{2}$ are $\eta$-separated, it follows that
\[
\eta^p|m_i(t)-m_i(s)|\le \int_{B_{1}\times B_{2}\cup B_2\times B_1} d(x,y)^p\,d\pi(x,y) \leq W_p(\mu_t,\mu_s)^p\leq |t-s|^p.
\]
For $t<s$ in $I$, split $[t,s]\subset I$ into $N$ subintervals of length $\frac{|t-s|}{N}$. Applying the previous argument to each subinterval and adding the resulting inequalities gives
\[
|m_i(t)-m_i(s)| \le N^{1-p}\eta^{-p}|t-s|^p.
\]
By letting $N\to \infty$, we obtain $m_i(t)=m_i(s)$. This proves the first assertion.

By Lemma~\ref{lem:configurations}, $\Conf_2(X)$ is rectifiably
path connected. For every $0<a\le\frac12$, the right-hand inequality in \eqref{eq:bilip-equivalence} holds, by the diagonal coupling.
Thus $q_a$ is $1$-Lipschitz and maps $\Conf_2(X)$ onto $E_a^*$.
Since the weighted and unweighted product metrics are bi-Lipschitz
equivalent, rectifiable configuration paths project to rectifiable
paths in $E_a^*$, including when $a=\frac12$. Therefore, for each $0<a\le \frac12$, $E_a^*\subset K_a$ where $K_a$ is some rectifiable component of $\Atm_2(X)$. If $\mu_0\in K_a$, then there exists some rectifiable path $(\mu_t)_{t\in[0,L]}$ in $K_a$ joining $\mu_0$ with $E_a^*$. By our previous argument, the unordered pair of atomic weights is locally constant on the connected interval $[0,L]$, hence constant. Thus the atomic weights of $\mu_0$ are $(1-a)$ and $a$, which implies that $\mu_0\in E_a^*$. Therefore $E_a^*=K_a$.

We next show that $\overline{E_a^*}^{\,W_p}=E_a$ for
$0<a\le\frac12$.
The fixed-weight argument preceding Proposition~\ref{lem:weighted-square}
shows that every $E_a$ is closed in $\PP(X)$, including $a=\frac12$.
Collisions can be approximated by distinct locations since the space is non-trivial and geodesic. Therefore, $\overline{E_a^*}^{\,W_p}=E_a$.

Finally, every Dirac measure lies in each $E_a$, whereas non-Dirac measures in $E_a$ belong to no other $E_b$ with $b\neq a$ and $0<b\le \frac12$.
Equation~\eqref{eq:dirac-intersection} follows,
and every isometry of $\PP(X)$ preserving $\Atm_2(X)$ setwise permutes its rectifiable components and their ambient closures. Whence it preserves $\DD(X)$ as well.
\end{proof}

\par\medskip
\noindent\begin{minipage}{\linewidth}
\makeatletter
\def\@captype{figure}
\makeatother
\centering
\begin{tikzpicture}[x=1cm,y=0.9cm,line join=round,line cap=round,font=\small]
  \coordinate (A) at (0,0);
  \coordinate (B) at (1.2,2.8);
  \fill[black!4] (A)--(B)
    --({1.2+3.7*cos(60)},{2.8+1.8*sin(60)})
    plot[domain=60:-30,samples=40]
      ({1.2+3.7*cos(\x)},{2.8+1.8*sin(\x)})
    --({3.7*cos(-30)},{1.8*sin(-30)})
    plot[domain=-30:60,samples=40]
      ({3.7*cos(\x)},{1.8*sin(\x)})--cycle;
  \foreach \fanangle in {60,54,...,-30} {
    \draw[black!18,thin] (A)--(B)
      --({1.2+3.7*cos(\fanangle)},{2.8+1.8*sin(\fanangle)})
      --({3.7*cos(\fanangle)},{1.8*sin(\fanangle)})--cycle;
  }
  \foreach \fanangle/\fancolor in {60/blue,15/orange,-30/green} {
    \filldraw[fill=\fancolor!9,fill opacity=0.45,
              draw=\fancolor!60!black,thick]
      (A)--(B)
      --({1.2+3.7*cos(\fanangle)},{2.8+1.8*sin(\fanangle)})
      --({3.7*cos(\fanangle)},{1.8*sin(\fanangle)})--cycle;
  }
  \draw[black,very thick] (A)--(B);
  \node[above,text=blue!60!black] at (3.05,4.36) {$E_{a_1}$};
  \node[anchor=west,text=orange!60!black] at (4.9,3.27) {$E_{a_2}$};
  \node[anchor=west,text=green!45!black] at (4.5,1.9) {$E_{a_3}$};
  \draw[black,thin] (-0.65,1.9)--(0.55,1.28);
  \node[anchor=east] at (-0.65,1.9) {$\DD(X)$};
  \draw[white,line width=3.8pt]
    plot[domain=60:-30,samples=40]
      ({0.48+2.59*cos(\x)},{1.12+1.26*sin(\x)});
  \draw[violet!85!black,line width=1.3pt,->,>=stealth]
    plot[domain=60:-30,samples=40]
      ({0.48+2.59*cos(\x)},{1.12+1.26*sin(\x)});
  \fill[violet!85!black] (1.775,2.211) circle (1.6pt);
  \fill[violet!85!black] (2.723,0.49) circle (1.6pt);
  \node[anchor=east,text=violet!85!black] at (1.65,2.24) {$\mu_0$};
  \node[below,text=violet!85!black] at (2.72,0.38) {$\mu_1$};
  \draw[violet!60!black,thin] (3.07,1.12)--(4.2,0.65)--(4.7,0.65);
  \node[anchor=west,align=left,text=violet!85!black] at (4.8,0.65)
    {$\mu_t=q_{a_1+t(a_3-a_1)}(x,y)$\\[3pt]
     continuous, $L_{W_p}(\mu)=\infty$};
\end{tikzpicture}
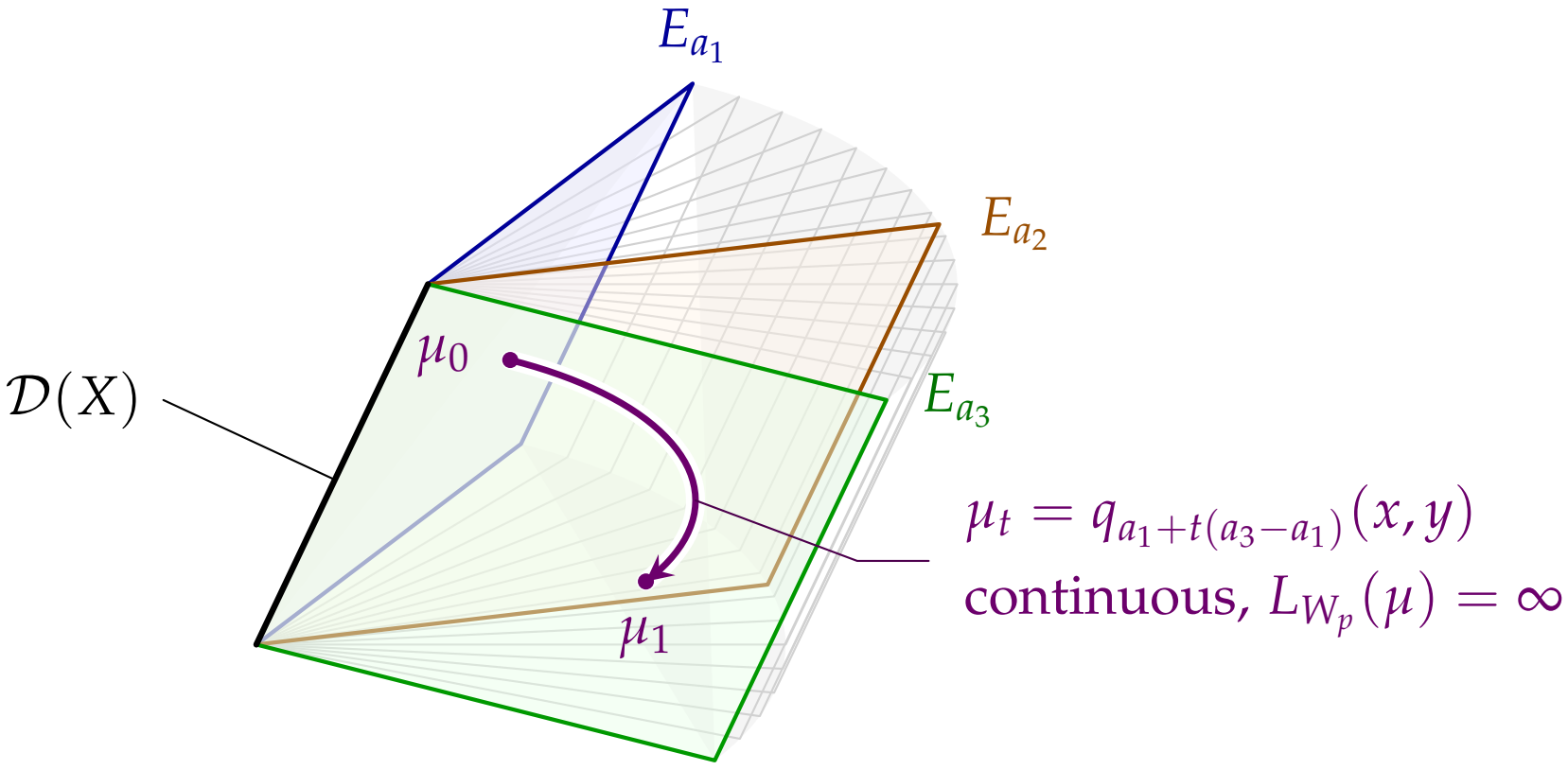
\caption{A schematic continuous fan of fixed-weight families,
with three pages highlighted, $0<a_1<a_2<a_3<\tfrac 12$.
Each page meets the other pages along the Dirac
spine; removing the spine leaves $E_a^*$. The shaded fan is meant to represent all the 
intermediate weights. For fixed $x\ne y$, the purple curve crosses
these pages without meeting the spine. It is continuous and has infinite length, since
$W_p(\mu_s,\mu_t)=d(x,y)(a_3-a_1)^{1/p}|s-t|^{1/p}$.}
\label{fig:weight-book}
\end{minipage}
\par\medskip

\begin{remark}\label{rem:continuous-weight-paths}
Under the hypotheses of Proposition~\ref{lem:components}, the two-point
stratum $\Atm_2(X)$ is path connected. To see the distinction from
rectifiable connectedness, fix $x\ne y$ and $0<a<b\le\tfrac12$.
The curve $\mu_t=q_{a+t(b-a)}(x,y)$, $0\le t\le1$, stays in
$\Atm_2(X)$ and satisfies
\[
 W_p(\mu_s,\mu_t)=C|t-s|^{1/p},
 \qquad C=d(x,y)(b-a)^{1/p}>0.
\]
It is continuous, but its length is infinite, since
\[
 \sum_{k=1}^N W_p(\mu_{(k-1)/N},\mu_{k/N})
 =CN^{1-1/p}\longrightarrow\infty.
\]
These weight-changing paths, together with rectifiable paths within
each $E_a^*$, connect the whole stratum. No rectifiable path in
$\Atm_2(X)$ joins $\mu_0$ to $\mu_1$, by Proposition~\ref{lem:components}.
In the ambient Wasserstein space, however, a constant-speed geodesic
$\gamma:[0,1]\to X$ from $y$ to $x$ gives the Wasserstein geodesic
\[
 \nu_t=a\delta_x+(1-b)\delta_y+(b-a)\delta_{\gamma(t)}
\]
between the same endpoints. It moves the excess mass from $y$ to $x$
and has three atoms for every $0<t<1$, so it leaves $\Atm_2(X)$.
Figure~\ref{fig:weight-book} schematically illustrates both the common
Dirac locus and a continuous path across the fixed-weight families.
\end{remark}

\begin{remark}
Assume that $X$ is non-trivial. Observe that one could also argue in a simpler manner to obtain the invariance of $\DD(X)$ out of the invariance of $\Atm_2(X)$.  Namely, since $\overline{\Atm_2(X)}^{W_p}=\CC_2(X)$, we have $\DD(X) = \overline{\Atm_2(X)}^{W_p}\setminus\Atm_2(X)$. In particular, for an isometry $\Phi$ of $\PP(X)$ which preserves $\Atm_2(X)$, we have
\[
\Phi(\DD(X))=\Phi(\overline{\Atm_2(X)}^{W_p}\setminus\Atm_2(X)) = \overline{\Atm_2(X)}^{W_p}\setminus\Atm_2(X) = \DD(X).
\]
Therefore, $\DD(X)$ is also preserved by $\Phi$. However, Proposition~\ref{lem:components} gives a more precise statement that we need for the proof of Theorem~\ref{thm:reduction}.
\end{remark}

\section{Weighted products fixing the diagonal}\label{sec:products}

In this section, we prove the following key rigidity result, underpinning our subsequent reduction. 

\begin{proposition}[Diagonal rigidity]\label{prop:diagonal-rigidity}
Let $X$ be a non-trivial geodesic Polish space. If $p=2$, we further assume that $X$ admits no Euclidean metric factor. For any $0 < a, b < \frac{1}{2}$, every isometry
\[
  F \colon (X^2, d_{a,p}) \longrightarrow (X^2, d_{b,p})
\]
which fixes the diagonal, i.e., $F(x,x) = (x,x)$ for all $x \in X$, satisfies $a = b$ and $F = \mathrm{id}$.
\end{proposition}

The proof of this result depends on Theorem~\ref{thm:product-compatibility}, a compatibility theorem for product decompositions of $\ell^p$-products of geodesic Polish spaces, which is analogous to Lytchak's \cite[Theorem~E]{Lyt26} for complete spaces at $p=2$.

\subsection{Affine subsets and product geodesics}\label{subsec:affine-maps}

A map $f:X\to Y$ between geodesic metric spaces is \emph{affine}
if it sends every constant-speed geodesic to a constant-speed geodesic
with the same parameter, allowing constant images. Equivalently, for
every constant-speed geodesic $\gamma:I\to X$ there is $\rho_\gamma\ge0$
such that
\[
 d_Y(f(\gamma(s)),f(\gamma(t)))=\rho_\gamma|s-t|
 \qquad(s,t\in I).
\]
Crucially here, the speed $\rho_\gamma$ may depend on $\gamma$. A bijection is an
\emph{affine equivalence} if it and its inverse are affine.

An \emph{affine subset} \cite{FL08} of a metric space is a subset isometric to
a convex subset of a normed vector space, together with the images
of its straight segments. These chosen segments form a
\emph{bicombing} $\Gamma$: for each ordered pair of points it specifies
the constant-speed segment corresponding to the straight segment
in the normed space. This bicombing is the chosen \emph{affine structure}.
For maps between affine subsets, affinity means preservation
of these chosen segments with their linear parametrizations.
In normed-space coordinates this reads as the familiar
\[
 f((1-t)x+ty)=(1-t)f(x)+tf(y)\qquad(0\le t\le1).
\]
Maximality of an affine subset is always understood among affine
extensions preserving its chosen segments, as in
\cite[Section 3]{FL08}.

The following lemma is standard; see, for example,
\cite[Lemma~5.3]{HHP25} for the two-factor case.

\begin{lemma}\label{lem:affine-products}
Let $(X_1,d_1),\dots,(X_n,d_n)$ be geodesic metric spaces.
For $1<p<\infty$, let $\rho_p$ be the $\ell^p$ product metric on
$X=\prod_{i=1}^n X_i$. A curve $\gamma:I\to X$ is a constant-speed
geodesic if and only if each coordinate curve is a constant-speed
geodesic, allowing constant curves.

Consequently, the class of constant-speed geodesics, viewed as
parametrized curves, is independent of $p$. For any $1<p,q<\infty$,
the identity map $\mathrm{id}:(X,\rho_p)\to(X,\rho_q)$ and its inverse
are affine; thus these spaces are \emph{affinely equivalent}.
\end{lemma}

In other words, the $\ell^p$ product metrics used here all have the same geodesics irrespective of $p$. That is, they have the same affine structure.

We end this subsection by noting that the same conclusion holds for positively weighted product metrics.
Indeed, the weights can be absorbed into the factor distances without
changing their constant-speed geodesics. In particular, the identity
between a weighted $\ell^p$ product and its $\ell^2$ product is an
affine equivalence. The coordinate projections of either product
are affine as well.

\subsection{Compatibility of product decompositions}

For $p=2$, the following theorem is a special case of Lytchak's
compatibility theorem \cite[Theorem~E]{Lyt26} for complete metric spaces
without a Euclidean factor, requiring no geodesicity assumption.
For $1<p<2$, the conclusion also follows from Lytchak's theorem by
passing to the snowflake metric $d^{p/2}$. The main substance therefore lies in the
case $p>2$, where the geodesicity assumption cannot in general be
omitted.

Indeed, for $p>2$, the metric $d(x,y)=\|x-y\|_2^{2/p}$ makes
$\mathbb R^2$ a Polish space, albeit not a geodesic one. Since
$d(x,y)^p=\|x-y\|_2^2$, the theorem of Pythagoras gives an
$\ell^p$-product decomposition along any pair of orthogonal lines
through the origin. Rotating the coordinate axes through an angle of $\pi/4$
gives a second such decomposition. Each coordinate axis meets each
rotated axis only at the origin, so the product of the four
intersections is a single point and cannot recover the plane.

\begin{theorem}[Compatibility of product decompositions]
\label{thm:product-compatibility}
Let $M$ be a non-empty geodesic Polish space and let $1<p<\infty$.
If $p=2$, assume that $M$ has no Euclidean metric factor. Suppose
\[
 M=A_1\times_p A_2=B_1\times_p B_2.
\]
Fix $o\in M$. Let $p_i(x)$ be the unique point in the
$A_i$-factor fibre through $o$ whose $A_i$-coordinate equals
that of $x$, and define $q_j$ analogously for the $B_j$-factors. Then
$p_iq_j=q_jp_i$ for all $i,j$. Set
\[
 M_{ij}=p_i(M)\cap q_j(M)\qquad(i,j\in\{1,2\}).
\]
Then the map
\begin{equation}\label{eq:common-refinement}
 M\longrightarrow M_{11}\times_p M_{12}\times_p M_{21}\times_p M_{22},
 \qquad z\longmapsto(p_iq_jz)_{i,j},
\end{equation}
is an isometry giving a common refinement of the two decompositions.
Grouping its factors by rows and columns recovers the original factors:
\[
 A_i\cong M_{i1}\times_p M_{i2},\qquad
 B_j\cong M_{1j}\times_p M_{2j}
 \qquad(i,j\in\{1,2\}).
\]
\end{theorem}

For the non-quadratic case, we first record an auxiliary lemma
on maximal affine subsets.
Let $Y\subset X$ be an affine subset with chosen bicombing
$\Gamma$, in the sense of Section~\ref{subsec:affine-maps}.
By \cite[Corollary 3.2]{FL08}, for any such $Y$, there exists a \emph{maximal} affine subset $Y \subset Y^\prime \subset X$, the bicombing of which extends $\Gamma$.
In particular, any geodesic segment in a metric space lies in a maximal affine
subset of that space. 

The following lemma is a direct extension of
\cite[Corollary~4.1]{FL08} to $\ell^p$ products,
$1<p<\infty$. 

\begin{lemma}[Maximal affine subsets of products are rectangular]
\label{lem:rectangular-affine}
Let $1<p<\infty$, $M=A\times_p B$ with $A,B$ geodesic metric spaces, and let $C\subseteq M$
be a maximal affine subset with chosen bicombing $\Gamma$.
Set $C_A=\operatorname{pr}_A(C)$ and $
  C_B=\operatorname{pr}_B(C),$
with the metrics inherited from $A$ and $B$, respectively.
Then
\[C=C_A\times_p C_B.
\]
Moreover, $C_A$ and $C_B$ admit affine bicombings whose
product coincides with $\Gamma$.
\end{lemma}

\begin{proof}
By Lemma~\ref{lem:affine-products},
the coordinate projections carry the chosen segments of $C$ to
constant-speed geodesics. Proposition 3.3 of \cite{FL08} makes
their images affine, with affine projections. Hence
$C_A\times_pC_B$ is affine and its product segments extend those
of $C$. It contains $C$, so maximality gives equality.
\end{proof}

\begin{proof}[Proof of Theorem~\ref{thm:product-compatibility}]
For $p=2$, the space $M$ is complete and has no line factor.
Lytchak's theorem gives the common refinement through $o$ by the
four intersections $M_{ij}$ \cite[Theorem~E]{Lyt26}. In these
coordinates $p_i$ retains row $i$ and $q_j$ retains column $j$,
setting the other coordinates to those of $o$. Hence $p_iq_j=q_jp_i$
is the projection onto $M_{ij}$, and the refinement map is
\eqref{eq:common-refinement}.

Assume for the rest of the proof that $p\ne2$.
For a real Banach space $E$, a bounded linear projection $P: E\to E$ is
an \emph{$L^p$-projection} if
\[
 \|v\|^p=\|Pv\|^p+\|(I-P)v\|^p\qquad(v\in E).
\]
We use Behrends's commuting-projections theorem: for $p\ne2$,
any two $L^p$-projections on $E$ commute
\cite{Beh76}; see also \cite[p.\ 22]{BE80}.

For $z\in M$, extend a geodesic from $o$ to $z$ to a maximal
affine subset $C$. By Lemma~\ref{lem:rectangular-affine}, we know that $C$ is
rectangular (in the $\ell^p$-product sense) \emph{for both} decompositions, with compatible affine
structures. Because of this, $p_i,q_j$ preserve $C$ and their restrictions to $C$ are
affine. Since $C$ is affine, we may identify it by an affine isometry
with a convex subset of a Banach space $V$, passing to the
completion of the ambient normed space if necessary.
After translating, we may assume that $o=0$. Set
\[
 E:=\overline{\operatorname{span}C}^{\,V}.
\]

Let $T$ denote any one of the above restrictions $p_i\vert_C$ and $q_j\vert_C$. Since $C$ is convex
and contains $0$, every vector in $\operatorname{span}C$ can be
written as $\lambda(x-y)$ with $\lambda>0$ and $x,y\in C$.
Affineness and $T(0)=0$ imply that the formula
\[
 \widetilde T\bigl(\lambda(x-y)\bigr)
 :=\lambda\bigl(Tx-Ty\bigr)
\]
yields a well-defined linear extension of $T$ to $\operatorname{span}C$.
To see this we first show well-definedness, then linearity: if $\lambda(x-y)=\mu(u-v)$, we have that
\[
 \frac{\lambda x+\mu v}{\lambda+\mu}
 =\frac{\lambda y+\mu u}{\lambda+\mu};
\]
applying $T$ and using affineness then gives
$\lambda(Tx-Ty)=\mu(Tu-Tv)$ and therefore well-definedness as required.
For additivity, write
\[
 \begin{gathered}
 \lambda(x-y)+\mu(u-v)=(\lambda+\mu)(x'-y'),\\
 x'=\frac{\lambda x+\mu u}{\lambda+\mu},\qquad
 y'=\frac{\lambda y+\mu v}{\lambda+\mu}.
 \end{gathered}
\]
Both $x',y'$ lie in $C$, and affineness gives the required identity.
Positive homogeneity is immediate; interchanging $x,y$ gives
$\widetilde T(-v)=-\widetilde T(v)$, proving linearity.

Since $T$ is $1$-Lipschitz,
\[
 \|\widetilde T(\lambda(x-y))\|
 =\lambda\|Tx-Ty\|
 \le\lambda\|x-y\|
 =\|\lambda(x-y)\|.
\]
Hence $\widetilde T$ extends uniquely by continuity to a bounded
linear operator on $E$ with norm at most $1$. Moreover, $T^2=T$
implies $\widetilde T^2=\widetilde T$ on $\operatorname{span}C$
by linearity, and on $E$ by continuity. Denote the resulting bounded
linear projections on $E$ by $P_i,Q_j$, respectively, i.e. we have set
$P_i\vert_C=p_i\vert_C$ and $Q_j\vert_C=q_j\vert_C$.

Fix $v\in C$. In the first product decomposition, write $0=(o_1,o_2)$
and $v=(v_1,v_2)$, so that $P_1v=(v_1,o_2)$ and $P_2v=(o_1,v_2)$.
The bicombing of Lemma~\ref{lem:rectangular-affine} takes midpoints
coordinatewise. Along the two diagonals in Figure~\ref{fig:product-midpoint},
the first coordinate traverses the same chosen segment in opposite
directions, while the second runs from $o_2$ to $v_2$ along both.
Thus both diagonals have midpoint $m=(m_1,m_2)$, where $m_i$ is the
chosen midpoint of $o_i$ and $v_i$. In the affine realization of $C$,
this gives $v/2=m=(P_1v+P_2v)/2$.

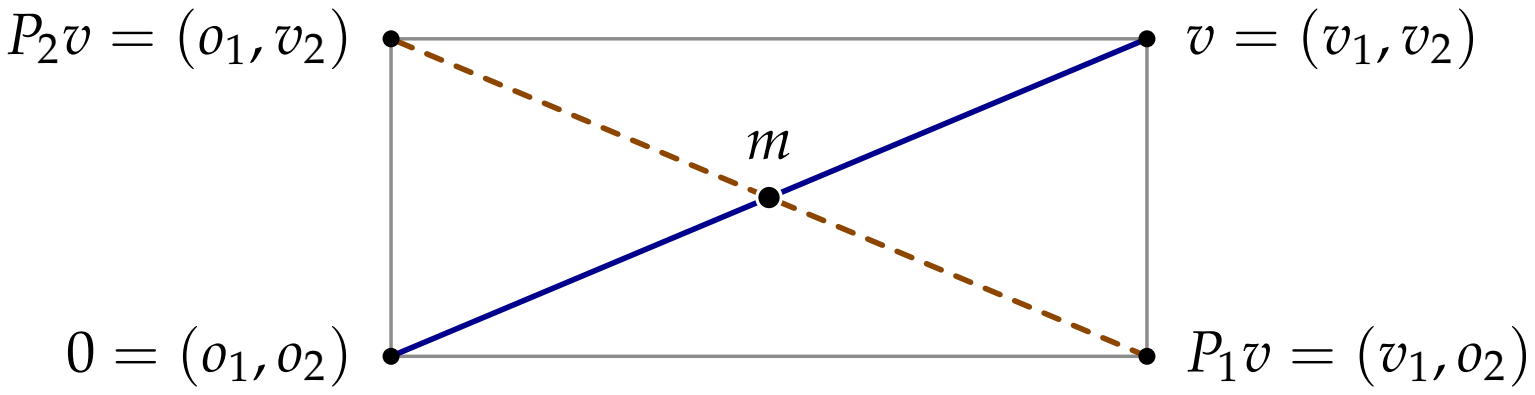
\begin{figure}[htbp]
\centering
\begin{tikzpicture}[font=\small, line cap=round, line join=round]
  \coordinate (base) at (0,0);
  \coordinate (first) at (5,0);
  \coordinate (second) at (0,2.1);
  \coordinate (tip) at (5,2.1);
  \path (base) -- coordinate[midway] (mid) (tip);

  \draw[black!45, line width=0.65pt] (base) rectangle (tip);
  \draw[blue!55!black, line width=1.05pt] (base) -- (tip);
  \draw[orange!55!black, dashed, line width=1.05pt] (first) -- (second);
  \foreach \corner in {base,first,second,tip}
    \fill (\corner) circle[radius=1.6pt];
  \filldraw[fill=black, draw=white, line width=0.6pt]
    (mid) circle[radius=2.3pt];

  \node[left=3pt]  at (base)   {$0=(o_1,o_2)$};
  \node[right=3pt] at (first)  {$P_1v=(v_1,o_2)$};
  \node[left=3pt]  at (second) {$P_2v=(o_1,v_2)$};
  \node[right=3pt] at (tip)    {$v=(v_1,v_2)$};
  \node[above=3pt] at (mid)    {$m$};
\end{tikzpicture}
\caption{The chosen segments from $0$ to $v$ (solid) and from $P_1v$
to $P_2v$ (dashed) have the same midpoint.}
\label{fig:product-midpoint}
\end{figure}

The same argument in the second decomposition gives $v=Q_1v+Q_2v$.

Together with the product metric, this gives on $C$
\[
 \begin{gathered}
 P_1+P_2=I,\qquad Q_1+Q_2=I,\\
 \|v\|^p=\|P_1v\|^p+\|P_2v\|^p
        =\|Q_1v\|^p+\|Q_2v\|^p.
 \end{gathered}
\]

The linear identities extend to $E$ by linearity and continuity.
For the norm identities, the product metric gives, for $x,y\in C$,
\[
 \|x-y\|^p
 =\sum_{i=1}^2\|P_ix-P_iy\|^p
 =\sum_{j=1}^2\|Q_jx-Q_jy\|^p.
\]
Since every vector in $\operatorname{span}C$ is a scalar multiple
of such a difference, linearity of the projections and homogeneity
of the norm give the asserted identities on $\operatorname{span}C$.
Continuity then extends them to $E$. Thus $P_i,Q_j$ are
$L^p$-projections on $E$.

Thus by Behrends's theorem, $P_iQ_j=Q_jP_i$ on $E$.
Restricting back to $C$ gives $p_iq_jz=q_jp_iz$. Since $z\in M$ was
arbitrary, the original metric projections $p_i,q_j$ commute on $M$.

\medskip
We now obtain the common refinement from commutation.
Commutativity gives $p_iq_j(M)=M_{ij}$, and using the two
product identities successively gives
\[
 d(u,v)^p=\sum_{i,j=1}^2 d(p_iq_ju,p_iq_jv)^p.
\]
For surjectivity, choose $z_{ij}\in M_{ij}$. For each $j$, assemble
$u_j$ using the first product, with $p_i u_j=z_{ij}$.
Then $p_iq_j u_j=q_jz_{ij}=z_{ij}=p_i u_j$ for both $i$, so
$q_j u_j=u_j$. Assemble $z$ using the second product with $q_jz=u_j$.
It has $p_iq_jz=z_{ij}$, as required.
Under this isometry, the $A_i$-factor fibre through $o$ corresponds
to the $i$th row and the $B_j$-factor fibre to the $j$th column,
which gives the stated grouping identities.
\end{proof}

\subsection{Diagonal rigidity}

\begin{proof}[Proof of Proposition~\ref{prop:diagonal-rigidity}]
Fix $o\in X$ and put $(M,D)=(X^2,d_{a,p})$.
The original product decomposition
has factor projections
\[
 P_1(x,y)=(x,o),\qquad P_2(x,y)=(o,y).
\]
Pulling back the target decomposition by the isometry $F=(F_1,F_2)$ gives
another product decomposition of $M$, with factor projections
\[
 Q_1(x,y)=F^{-1}(F_1(x,y),o),\qquad
 Q_2(x,y)=F^{-1}(o,F_2(x,y)).
\]
Absorbing the weights into the factor metrics gives two $\ell^p$
decompositions of the geodesic Polish space $M$ through $(o,o)$,
since $F(o,o)=(o,o)$. When $p=2$, a splitting line in
$M=\sqrt a\,X\times_2\sqrt{1-a}\,X$ would project to a splitting
line in at least one of the two scaled copies of $X$
\cite[Proposition~3.2]{FLS25}, contrary to the hypothesis on $X$.
Thence Theorem~\ref{thm:product-compatibility} gives $P_iQ_k=Q_kP_i$
for every $i,k$.

For $k=1,2$, define maps $r_k,s_k:X\to X$ by
\[
 r_k(x)=F_k(x,o),\qquad s_k(x)=F_k(o,x).
\]
Set $b_1=b$ and $b_2=1-b$. For $m=(x,y)$ and $m'=(x',y')$,
commutativity gives
\begin{align*}
 b_k\,d(F_k(m),F_k(m'))^p
 &=D(Q_km,Q_km')^p\\
 &=\sum_{i=1}^2D(P_iQ_km,P_iQ_km')^p\\
 &=\sum_{i=1}^2D(Q_kP_im,Q_kP_im')^p\\
 &=b_k\bigl(d(r_kx,r_kx')^p+d(s_ky,s_ky')^p\bigr).
\end{align*}
Dividing by $b_k>0$, we obtain
\begin{equation}\label{eq:coordinate-splitting}
 d(F_k(x,y),F_k(x',y'))^p
 =d(r_kx,r_kx')^p+d(s_ky,s_ky')^p.
\end{equation}

We next show that for $k=1,2$ the pair $(r_k,s_k)$ defines a product
decomposition of $X$. Since $F_k(x,x)=x$, applying
\eqref{eq:coordinate-splitting} to diagonal points gives
\[
 d(x,x')^p=d(r_kx,r_kx')^p+d(s_kx,s_kx')^p.
\]
Thus for $k=1,2$, the map
\[
 H_k:X\longrightarrow r_k(X)\times_p s_k(X),
 \qquad H_k(x)=(r_kx,s_kx),
\]
is an isometric embedding, where the images carry the metrics
inherited from $X$. To prove surjectivity, take $x,y\in X$ and
put $w=F_k(x,y)$. Comparing $(x,y)$ with $(w,w)$ in
\eqref{eq:coordinate-splitting} yields
\[
 0=d(r_kx,r_kw)^p+d(s_ky,s_kw)^p.
\]
Whence $r_kx=r_kw$ and $s_ky=s_kw$. In other words, $H_k(w)=(r_kx,s_ky),$ showing surjectivity.

Taking $y=o$ and $x=o$, respectively, also shows that
\[
 H_k(r_kx)=(r_kx,o),\qquad H_k(s_kx)=(o,s_kx).
\]
Consequently, $r_k,s_k$ are precisely the factor projections
through $o$ for this decomposition.

Now $F:(X^2,d_{a,p})\to (X^2,d_{b,p})$ is an isometry and so,
\begin{equation}\label{eq:coefficient-identity}
\begin{split}
a\,d(x,x')^p &= d_{a,p}((x,o),(x^\prime,o))^p\\ 
&= d_{b,p}(F(x,o),F(x^\prime,o))^p\\
&= b\,d(r_1x,r_1x')^p+(1-b)d(r_2x,r_2x')^p.
\end{split}
\end{equation}

Set $Y_k=r_k(X)$ and $Z_k=s_k(X)$, so that
$X=Y_1\times_p Z_1=Y_2\times_p Z_2$, with the factors identified
with their fibres through $o$. Applying
Theorem~\ref{thm:product-compatibility} gives
\[
 X\cong
 (Y_1\cap Y_2)\times_p(Y_1\cap Z_2)
 \times_p(Z_1\cap Y_2)\times_p(Z_1\cap Z_2).
\]
Recall that $r_k$ is the identity on $Y_k$ and sends $Z_k$ to $o$.

If $Y_1\cap Y_2$ contains a point $x\ne o$, applying
\eqref{eq:coefficient-identity} to $x,o$ gives
$a\,d(x,o)^p=d(x,o)^p$, hence $a=1$.
Similarly, a point distinct from $o$ in $Z_1\cap Y_2$ or
$Z_1\cap Z_2$ would force $a=1-b$ or $a=0$, respectively.
All three possibilities contradict $0<a,b<\frac12$. Thus
\[
 Y_1\cap Y_2=Z_1\cap Y_2=Z_1\cap Z_2=\{o\}.
\]
The common refinement therefore implies that the remaining
factor fibre $Y_1\cap Z_2$ is all of $X$. Consequently,
\[
 r_1x=s_2x=x,\qquad r_2x=s_1x=o
 \qquad(x\in X).
\]
Since $X$ is non-trivial, substituting two distinct points into
\eqref{eq:coefficient-identity} now gives $a=b$.

Finally, apply \eqref{eq:coordinate-splitting} to $(x,y)$ and
$(x,x)$ for $k=1$, and to $(x,y)$ and $(y,y)$ for $k=2$.
Using diagonal fixation, we obtain
\[
 \begin{aligned}
 d(F_1(x,y),x)^p&=d(x,x)^p+d(o,o)^p=0,\\
 d(F_2(x,y),y)^p&=d(o,o)^p+d(y,y)^p=0.
 \end{aligned}
\]
Hence $F=\mathrm{id}$.
\end{proof}

\section{The two-point reduction}\label{sec:reduction}

\begin{lemma}\label{lem:interval}
Let $I$ be a non-trivial closed interval in $\mathbb E$, possibly
unbounded. Every isometry of $\PP(I)$ is a push-forward if $p\ne2$
or if $I\ne\mathbb E$.
\end{lemma}

\begin{proof}
For closed bounded intervals, full isometric rigidity follows, after
translation and rescaling, from \cite[Theorem~2.6]{GTV20}.
For the real line with $p\ne2$, it follows from
\cite[Theorem~3.16]{GTV20}.
The case of a closed ray follows from \cite[Theorem~C]{CGKS26}.
\end{proof}

\begin{proof}[Proof of Theorem~\ref{thm:reduction}]
Necessity and uniqueness are immediate. The singleton case is
trivial. If $X$ is isometric to a real interval, completeness makes
that interval closed. Lemma~\ref{lem:interval} applies, since the
factor hypothesis excludes the whole line when $p=2$.
We may therefore assume that $X$ is not isometric to a real interval.
Assume $\Phi(\Atm_2(X))=\Atm_2(X)$. By Proposition~\ref{lem:components},
$\Phi$ induces a base isometry $f$ on $\DD(X)$.
Normalize to $\Psi=(f^{-1})_\#\Phi$, fixing $\DD(X)$ pointwise.
The rectifiable components of $\Atm_2(X)$ give a bijection
\[
 \theta:(0,\tfrac12]\to(0,\tfrac12],\qquad
 \Psi(E_a^*)=E_{\theta(a)}^*.
\]
It is a homeomorphism: the smaller-mass function on $\Atm_2(X)$
is continuous, as seen in disjoint neighborhoods of the two
limiting atoms, and $a\mapsto q_a(x,y)$ at fixed $x\ne y$
is a continuous section. Compose with $\Psi$ and $\Psi^{-1}$.
The endpoint $\frac12$ is the unique point whose deletion leaves
the parameter interval connected, so it is fixed by $\theta$.

For $a<\frac12$ put $b=\theta(a)<\frac12$.
Taking closures gives $\Psi(E_a)=E_b$.
Proposition~\ref{lem:weighted-square} identifies
$q_b^{-1}\Psi q_a$ with an isometry
$(X^2,d_{a,p})\to(X^2,d_{b,p})$ fixing the diagonal.
Proposition~\ref{prop:diagonal-rigidity} gives $a=b$ and the identity.
Hence all unequal-weight two-point measures are fixed.
Continuity handles weight $\frac12$, and
Proposition~\ref{prop:determination} gives $\Psi=\mathrm{id}$.
\end{proof}

Che--Galaz-Garc\'ia--Kerin--Santos-Rodr\'iguez~\cite[Theorem~A]{CGKS26} proved
non-rigidity for products with a Hilbert factor and a proper cofactor.
A Polish cofactor need not be proper. The following coupling argument
gives the line-factor obstruction for every Polish cofactor.

\begin{proposition}\label{prop:euclidean}
Let $Y$ be any non-empty Polish metric space and set
$X=\mathbb{E}\times_2Y$. Then $\mathscr P_2(X)$ has a non-identity
isometry fixing every Dirac measure and preserving every support
cardinality. In particular, it is not induced by a base isometry.
\end{proposition}

\begin{proof}
For $\mu\in\mathscr P_2(X)$, set
$m_\mu=\int s\,d\mu(s,y)$ and define
\[
 R_\mu(s,y)=(2m_\mu-s,y),\qquad \Theta(\mu)=(R_\mu)_\#\mu.
\]
The map $R_\mu$ is a base isometry, so $\Theta(\mu)$ has finite
second moment and the same support cardinality as $\mu$.
For any coupling $\pi$ of $\mu,\nu$, its squared cost is
\[
 |m_\mu-m_\nu|^2+
 \int\!\bigl(|(s-m_\mu)-(t-m_\nu)|^2+d_Y(y,z)^2\bigr)
       \,d\pi((s,y),(t,z)).
\]
The cross term vanishes because the centred coordinates have mean zero.
Pushing $\pi$ forward by $R_\mu\times R_\nu$ negates both centred
coordinates and preserves this cost. This bijects the coupling sets;
taking infima proves that $\Theta$ preserves $W_2$.
It preserves $m_\mu$, so $\Theta^2=\mathrm{id}$. It fixes every Dirac
but changes $\frac13\delta_{(0,y)}+\frac23\delta_{(1,y)}$ for any
$y\in Y$, and therefore cannot be a base push-forward.
\end{proof}

\section{Tools for atomic recognition}
\label{sec:atomic-tools}

For $\mu\in\PP(X)$, we use the pointed inner tangent cone of
\cite[Section 2.1]{Len26}. Consider the set of constant-speed
Wasserstein geodesics defined on an interval containing zero in its
interior and taking the value $\mu$ at zero, equipped with the pseudometric
\[
 d(\gamma,\eta)
   =\limsup_{t\downarrow0}\frac{W_p(\gamma_t,\eta_t)}{t}.
\]
Identify geodesics at zero distance and take the completion of the resulting quotient. Denote the resulting
pointed metric space by $\InnC_\mu\PP(X)$, with origin the constant
geodesic. An ambient isometry induces a pointed isometry of these
cones by composition with the geodesics; consequently, both the
pointed isometry type and the Hausdorff dimension of the inner cone
are metric invariants.

The following lemma will be fundamental in the next sections.
It combines the optimality of monotone couplings on the real
line~\cite[Lemma~2.8 and Theorem~2.9]{San15} with the contraction
of Wasserstein distances under $1$-Lipschitz maps.

\begin{lemma}\label{lem:calibrated-motion}
Let $g:X\to\mathbb R$ be 1-Lipschitz and let $\mu\in\PP(X)$.
Suppose, for parameters $u$ in a neighborhood of zero, that
$F_u:\mathbb R\to\mathbb R$ is increasing and $T_u:X\to X$ is
measurable, with $T_0=\mathrm{id}$, such that
\[
 g(T_u x)=F_u(g(x)),\qquad
 d(T_u x,T_v x)=|F_u(g(x))-F_v(g(x))|
\]
for $\mu$-almost every $x$. Assume
$\sup_{x\in X}d(T_u x,x)<\infty$ for each $u$.
Then
\[
 W_p^p((T_u)_\#\mu,(T_v)_\#\mu)
 =\int_X |F_u(g(x))-F_v(g(x))|^p\,d\mu(x).
\]
\end{lemma}

\begin{proof}
Coupling the two images of each original point gives the upper
bound. Push any coupling forward by $g\times g$ for the lower
bound. The coupling $(F_u,F_v)_\#(g_\#\mu)$ is monotone and
therefore optimal for the cost $|s-t|^p$ on the line.
The two bounds coincide.
\end{proof}

For measures with fixed atomic weights, the Wasserstein metric agrees locally with a weighted product metric. This observation already appears in \cite[Section~3]{Len26} in the Riemannian setting for $p=2$;
we record its elementary proof in the general setting.

\begin{lemma}\label{lem:local-atomic}
Let $(Z,d)$ be any metric space, let $x_1,\ldots,x_n\in Z$
be distinct, and let $a_i>0$ with $\sum_{i=1}^{n} a_i=1$.
There is $\varepsilon>0$ such that the balls $B_\varepsilon(x_i)$
are pairwise disjoint and for all $y_i,z_i\in B_{\varepsilon}(x_i)$,
\begin{equation}\label{eq:local-atomic-chart}
 W_p\left(\sum_{i=1}^{n} a_i\delta_{y_i},\sum_{i=1}^{n}a_i\delta_{z_i}\right)^p
 =\sum_{i=1}^{n} a_i d(y_i,z_i)^p.
 \qquad
\end{equation}
\end{lemma}

\begin{proof}
When $n=1$ there is nothing to prove. Suppose therefore that $n \ge 2$, and choose $\varepsilon$ so that
\[
0 < \varepsilon < \frac{1}{4}\min_{i\ne j} d(x_i,x_j).
\]
It follows that $d(y_i,z_i) < d(y_i,z_j)$ for all $i\ne j$. Hence the diagonal coupling has the required marginals and, at each source atom, achieves the least possible transport cost independently.
\end{proof}

\section{Riemannian manifolds}\label{riem:section}

Fix $1<p<\infty$. Throughout this section, $M$ is a smooth,
finite-dimensional, connected, complete Riemannian manifold without boundary;
a one-point manifold is allowed. Write $d=d_M$ for the Riemannian
length distance. We prove Theorem~\ref{riem:application} by recognizing
support cardinality through the Hausdorff dimension of the inner
cone. The argument uses
Lemma~\ref{lem:calibrated-motion} and does not require a description
of the entire inner cone at an infinitely supported measure.

\subsection{Geodesics and local atomic metric}

We use the dynamical representation and cyclical monotonicity recalled
in Section~\ref{sec:preliminaries}. For Riemannian manifolds, these imply
that optimal trajectories cannot meet at an interior time unless they
coincide.
The following lemma is the standard no-crossing property of
dynamical optimal plans in our Riemannian setting; see
\cite[Theorem~7.30(iv)]{Vil09}. The corollary records its
consequence for measures with finite support; cf. \cite[Observation~2.6]{SR22}.

\begin{lemma}\label{riem:no-meeting}
Let $\Lambda$ be a dynamical optimal plan and let
$\gamma,\eta\in\supp\Lambda$. If $\gamma(t_0)=\eta(t_0)$ for some
$t_0\in(0,1)$, then $\gamma=\eta$.
\end{lemma}

\begin{corollary}\label{riem:interior}

Let $\{\mu_t\}_{t\in [0,1]}$ be a constant speed geodesic. Suppose for some $s\in (0,1)$, $\mu_s= \sum_{i=1}^na_i\delta_{x_i}$, where the $x_i$ are all distinct, and $a_i>0$. Then there exist constant speed minimizing geodesics $\gamma_1,\cdots,\gamma_n$ such that $\gamma_i(s)=x_i$,  and
\[
 \mu_t=\sum_{i=1}^n a_i\delta_{\gamma_i(t)},\qquad 
\]
for every $t\in [0,1]$.
\end{corollary}

\subsection{The inner cone at a finitely supported measure}

We use the pointed inner tangent cone from
Section~\ref{sec:atomic-tools}.

\begin{proposition}\label{riem:finite-cone}
If $\mu=\sum_{i=1}^n a_i\delta_{x_i}$, where the $x_i$ are all distinct and $a_i>0$ for all $i$, then there exists an isometry
\begin{equation}\label{riem:finite-cone-formula}
 \InnC_\mu\PP(M)\cong
 \left(\prod_{i=1}^n T_{x_i}M,\quad
       \|(v_i)\|=\left(\sum_{i=1}^n a_i|v_i|^p\right)^{1/p}\right).
\end{equation}
In particular, $\mathrm{dim}_{H}\InnC_{\mu}\PP(M)= n\mathrm{dim}_{H}M$.
\end{proposition}
In the above, $\mathrm{dim}_{H}$ denotes Hausdorff dimension.

\begin{proof}
Choose $\varepsilon>0$ coming from Lemma \ref{lem:local-atomic}. Then choose strongly convex neighborhoods
$B_i\subset B_\varepsilon(x_i)$ inside the balls that are supplied by
Lemma~\ref{lem:local-atomic}. The formula
\eqref{eq:local-atomic-chart} holds on these neighborhoods by construction. Now fix an $n$-tuple $v=(v_i)_{i=1}^n\in \prod_{i=1}^nT_{x_i}M$. For each $i$, there exists a $T_i>0$ such that $\exp_{x_i}(tv_i)\in B_i\subseteq B_{\varepsilon}(x_i)$ for $t\in [-T_i,T_i]$ for each $i$, and $t\mapsto \exp_{x_i}(tv_i)$ is a constant-speed minimizing geodesic for all $t\in [-T_i,T_i]$. Put $T= \min_{1\leq i \leq n}T_i>0$. For $t\in [-T,T]$, put

\[\mu_t^{v}= \sum_{i=1}^{n}a_i \delta_{\exp_{x_i}(tv_i)}.\]

We will verify that $\mu_t^v$ is a two-sided constant-speed Wasserstein geodesic; indeed, by Lemma \ref{lem:local-atomic},

\[W_p^p(\mu_s^v,\mu_t^v)=|t-s|^p \sum_{i=1}^{n}a_i|v_i|^p.\]

Since the sum is independent of $s,t$, we see that for each $v$, $\mu^v$ is a constant-speed geodesic. Whence, $[\mu^v]\in \mathrm{Inn}C_{\mu}\PP(M)$.

We therefore have an assignment $v\mapsto [\mu^v]$. We will verify that this map is the desired isometric embedding. It is straightforward to verify this map is well-defined. For the embedding property, Lemma \ref{lem:local-atomic} gives

\[ W_p^p(\mu_t^v,\mu_t^w)=\sum_{i=1}^{n}a_id^p(\exp_{x_i}(tv_i),\exp_{x_i}(tw_i)).\]

Dividing by $t^p$ and taking limits, we get the desired isometric embedding property. In more detail, the first-order metric in normal coordinates and
\eqref{eq:local-atomic-chart} give
\[
\sum_{i=1}^{n} a_i\lim_{t\downarrow0}
      \frac{d(\exp_{x_i}(tv_i),\exp_{x_i}(tw_i))^p}{t^p}
 =\sum_{i=1}^{n} a_i|v_i-w_i|^p.
\]

Thus the map is an isometric embedding. We now check the map is surjective. First consider a two-sided geodesic $\gamma\colon [-\tau,\tau]\rightarrow \PP(M)$ through $\mu$. In particular, by hypothesis, $\gamma_0= \sum_{i=1}^{n}a_i\delta_{x_i}$. Now Corollary \ref{riem:interior} ensures that  there exist $\gamma_1,\ldots,\gamma_n$ constant-speed minimizing geodesics with $\gamma_i(0)=x_i$, for $i=1,\ldots,n$ and $\gamma_t= \sum_{i=1}^{n}a_i\delta_{\gamma_i(t)}$ for each $t$. Put $v_i=\dot\gamma_i(0)$ and $v=(v_i)_{i=1}^n$. Hence for small $t$,  
\[ \gamma_t=\mu^v_t.\]

Thus, $[\gamma]=[\mu^v]$. It follows that the image of the mapping $v\mapsto [\mu^v]$ is dense in  $\mathrm{Inn}C_{\mu}\PP(M).$ Since the map is an isometric embedding and its domain is complete, its image is closed in $\mathrm{Inn}C_{\mu}\PP(M)$. These conditions clearly imply that the spaces under consideration are isometric.
\end{proof}

\subsection{Arbitrarily many directions at infinite support}

To distinguish two-point measures from arbitrary measures, the finite
calculation must be complemented by a lower bound at infinite support.
The next lemma gives more than this: any $k$ distinct support points
supply an isometric $\ell_p^k$ inside the inner cone.

\begin{lemma}\label{riem:radial-box}
Suppose $\dim M>0$ and $\supp\mu$ contains $k$ distinct points.
There exist constants $c_1,\ldots,c_k>0$, a neighborhood $U$ of
$0$ in $\mathbb{E}^k$, and measures $\mu_u\in\PP(M)$, $u\in U$,
with $\mu_0=\mu$ and
\begin{equation}\label{riem:radial-box-formula}
 W_p(\mu_u,\mu_v)^p=\sum_{i=1}^k c_i|u_i-v_i|^p
 \qquad(u,v\in U).
\end{equation}
Consequently $\InnC_\mu\PP(M)$ contains a pointed isometric copy
of $\ell_p^k$.
\end{lemma}

\begin{proof}
Choose distinct $z_1,\ldots,z_k\in\supp\mu$ and normal balls
$B_j=B_{R_j}(o_j)$ with pairwise disjoint compact closures,
$R_j<\operatorname{inj}(o_j)$, and $z_j\in B_j\setminus\{o_j\}$. Put $s_i=R_i-d(o_i,z_i)$. Then $s_i>0$.

Varying the radii slightly, we may assume that the $s_i$ are pairwise distinct and different from every $R_j$.
The function
\[
 g(x)=\max_{1\le j\le k}\bigl(R_j-d(o_j,x)\bigr)_+
\]
is 1-Lipschitz. Clearly, $g$ equals $R_j-r$ on $B_j$, where $r=d(o_j,x)$,
and is identically $0$ outside the balls.

Choose disjoint open intervals $J_i$ around $s_i$ avoiding $0$ and
all $R_j$, and non-negative functions $\chi_i\in C_c^\infty(J_i)$
with $\chi_i(s_i)>0$. For $u$ in a sufficiently small open box
$U$ about $0$, the maps
\[
 F_u(r)=r+\sum_{i=1}^k u_i\chi_i(r)
\]
are strictly increasing and fix $0$ and every $R_j$.
In polar coordinates $x=\exp_{o_j}(r\theta)$ on $B_j\backslash \{o_j\}$, put
\[
 T_u(x)=\exp_{o_j}\bigl((R_j-F_u(R_j-r))\theta\bigr).
\]
Set $T_u(o_j)=o_j$ and $T_u(z)=z$ for $z\notin \bigcup_{j=1}^kB_j$.

We now verify that the maps are well defined and measurable; the latter is obvious, thus we verify the former. To that end observe that if $x=\mathrm{exp}_{o_j}(r\theta)$ in $B_j\backslash \{o_j\}$, then $0<R_j-r<R_j$. Since $F_u$ is strictly increasing,

\[F_u(0)<F_{u}(R_j-r)<F_u(R_j).\]

However, by construction, $F_u(0)=0$ and $F_u(R_j)=R_j$. Whence, $0<R_j-F_u(R_j-r)<R_j$. This easily implies the so desired well definedness property.

Now put $\mu_u=(T_u)_\#\mu$ . Observe that  $T_u$ is of bounded distance from the identity map. Whence $\mu_u$ belongs to $\PP(M)$.

The construction above gives, for every $x$,
\begin{equation}\label{riem:scalar-calibration}
 g(T_u(x))=F_u(g(x)),\qquad
 d(T_u(x),T_v(x))=|F_u(g(x))-F_v(g(x))|.
\end{equation}
For the second equality, both images lie on the same minimizing
radial segment. 
Lemma~\ref{lem:calibrated-motion} now gives
\[
 W_p(\mu_u,\mu_v)^p
 =\int_M|F_u(g(x))-F_v(g(x))|^p\,d\mu(x)
= \int_{M}\left|\sum_{i=1}^k(u_i-v_i)\chi_i(g(x))\right|^pd\mu(x).\]

Fix $x\in M$. Since the supports of $\chi_i$ are disjoint, there exists at most one $j$ such that $\chi_j(g(x))\neq 0$. Whence, the latter expression is precisely

\[\int_{M} \sum_{i=1}^k |u_i-v_i|^p\chi_i(g(x))^p d\mu(x).\]

Put
\[
 c_i=\int_M\chi_i(g(x))^p\,d\mu(x).
\]

Note that $c_i>0$ in view of $z_i\in\supp\mu$ and $g(z_i)=s_i$. Combining the above, we get the desired equality:

\[ W_p(\mu_u,\mu_v)^p= \sum_{i=1}^kc_i|u_i-v_i|^p.\]

For any $a\in\mathbb R^k$, since $U$ is an open neighborhood of $0$, there exists a small $T>0$ such that  $ta\in U$ for all $t\in [-T,T]$; consider the curve $t\mapsto\mu_{ta}$. By what we have shown above, $\mu_{ta}$ is a $W_p$-geodesic. Hence its equivalence class is in the inner tangent cone. Moreover, for sufficiently small $t>0$, from the equality above, we obtain
\[\frac{W_p(\mu_{ta},\mu_{tb})}{t}=\left(\sum_{i=1}^{k} c_i|a_i-b_i|^p\right)^{1/p}.\]
Whence, 
\[\lim_{t\downarrow 0} \frac{W_p(\mu_{ta},\mu_{tb})}{t}=\left(\sum_{i=1}^{k}c_i|a_i-b_i|^p\right)^{1/p}.\]
Via rescaling, we easily obtain the desired isometric embedding of $\ell^k_p$.
\end{proof}

\begin{proposition}\label{riem:recognition}
Let $m=\dim M>0$. For every $\mu\in\PP(M)$,
\begin{equation}\label{riem:dimension-formula}
 \dimH\bigl(\InnC_\mu\PP(M)\bigr)
 =\begin{cases}
      mn,& |\supp\mu|=n<\infty,\\
      \infty,& |\supp\mu|=\infty.
   \end{cases}
\end{equation}
In particular, for every
integer $n\ge1$ the exact $n$-point stratum of $\PP(M)$ is given by
\begin{equation}\label{riem:intrinsic-strata}
 \Atm_n(M)=\{\mu:\dimH\bigl(\InnC_\mu\PP(M)\bigr)=mn\}.
\end{equation}
\end{proposition}

\begin{proof}
 (\ref{riem:dimension-formula}) is now a direct consequence of the results proved. Indeed, proposition ~\ref{riem:finite-cone} clearly handles the finite support case. For infinite
support, Lemma~\ref{riem:radial-box} embeds $\ell_p^k$ isometrically
in the inner cone for every $k$.  The proposition now obviously follows.

\end{proof}

\subsection{Application of the two-point reduction}

\begin{proof}[Proof of Theorem~\ref{riem:application}]
If one base is a point, the result is immediate. So assume both dimensions are positive. Isometries preserve inner
cones and their Hausdorff dimensions. Fix $x\in M$. Then $\delta_x\in  \mathcal{A}_1(M)$. So by Proposition \ref{riem:recognition} 
\[\mathrm{dim}(M)= \mathrm{dim}_{H}(\mathrm{Inn}C_{\delta_x}\PP(M)).\]
What is more, since $\Phi$ is an isometry,
\[\mathrm{dim}_{H}(\mathrm{Inn}C_{\delta_x}\PP(M))=\mathrm{dim}_{H}(\mathrm{Inn}C_{\Phi(\delta_x)}\PP(N)).\]
However, (\ref{riem:dimension-formula}) shows that 
\[\mathrm{dim}_H(\mathrm{Inn}C_{\Phi(\delta_x)}\PP(N))\geq \mathrm{dim}(N).\]
Thus $\mathrm{dim}(M)\geq \mathrm{dim}(N)$. Applying the same argument to $\Phi^{-1}$ yields $\mathrm{dim}(N)\geq \mathrm{dim}(M)$. Whence, $\dim M=\dim N$,
and we also get
\[
 \Phi(\Atm_n(M))=\Atm_n(N)\qquad(n\ge1).
\]
Equation~\eqref{riem:dimension-formula} also preserves infinite support.
The case $n=1$ defines a bijection $f:M\to N$ by
$\Phi(\delta_x)=\delta_{f(x)}$. Since
$W_p(\delta_x,\delta_y)=d(x,y)$, it is a metric isometry and therefore
a Riemannian isometry by Myers--Steenrod.

Now suppose $p\ne2$, or $p=2$ and $M$ has no Euclidean metric factor.
The manifold $M$ is separable and complete; by Hopf--Rinow, it is geodesic.
The self-isometry $\Psi=(f^{-1})_\#\Phi$ of $\PP(M)$ preserves
$\Atm_2(M)$. Theorem~\ref{thm:reduction}
gives $\Psi=h_\#$ for a base isometry $h$. Since $\Psi$ fixes every
Dirac measure, $h=\mathrm{id}$, and consequently $\Phi=f_\#$.
The action on Dirac measures proves uniqueness.
\end{proof}

\begin{remark}\label{riem:scope}
Proposition~\ref{riem:recognition} uses every exponent $1<p<\infty$, including
$p=2$, and includes the real line. Its conclusion at $p=2$ is support cardinality
preservation; Euclidean factors still obstruct rigidity there.
The absence of boundary is relevant to the finite-cone formula:
on an interval, an endpoint atom has no non-zero two-sided velocity.
\end{remark}

\section{Compact Alexandrov Spaces}\label{alex:section}
In this section, we prove Theorem \ref{alex:application}. Throughout, $X$ will denote a non-empty compact Alexandrov space with curvature bounded from below. We further assume that $X$ has positive and finite dimension $n$. For $x\in X$, we let $(T_xX,d_{T_xX})$ denote the tangent cone at $x$. It is the Euclidean cone over the space of directions $\Sigma_x$ at $x$. We denote the vertex by $o$. For $v\in T_xX$, we write $|v|=d_{T_xX}(v,o)$. Given a constant-speed minimizing geodesic $\gamma$ starting at $\gamma(0)=x$, $\gamma^+(0)$ denotes the velocity of $\gamma$ in $T_xX$. For the constant geodesic, we put $\gamma^+(0)=o$. Endowed with the natural cone metric, $T_xX$ is a finite-dimensional Alexandrov space with curvature bounded below by $0$. For references to these facts and more, see \cite{BGP92}. We now record a few preliminaries concerning regular points.

\begin{definition}
A point $x\in X$ is a \textit{regular point} if $T_xX$ is isometric to $\mathbb{E}^n$. Let $\mathcal{R}(X)$ denote the set of all regular points in $X$.
\end{definition}

Note that $\mathcal{R}(X)$ is a dense subset of $X$; see \cite[Theorem 10.8.5]{burago-burago-ivanov}. However, $\mathcal{R}(X)$ need neither be open nor closed; see \cite{otsu-shioya}.

\begin{proposition}
\label{geodesics-in-alex-spaces}

There exists a constant $C=C(X)$ such that for any two constant-speed minimizing geodesics $\gamma_1,\gamma_2\colon [0,\epsilon]\rightarrow X$ with $x=\gamma_1(0)=\gamma_2(0)$, the following holds:

\begin{enumerate}
    \item $d(\gamma_1(t),\gamma_2(t))\leq Ct d_{T_xX}(\gamma_1^{+}(0),\gamma_2^{+}(0))$ for all $0\leq t\leq \epsilon$.
    \item $\lim_{t\downarrow 0}\frac{d(\gamma_1(t),\gamma_2(t))}{t}= d_{T_xX}(\gamma_1^{+}(0),\gamma_2^{+}(0))$.
\end{enumerate}

\end{proposition}
\begin{proof}
For the first part, see \cite[Lemma 2.10]{quantitative-stability-of-wasserstein-barycenters}, applied to the vectors $t\gamma_1^+(0)$ and $t\gamma_2^+(0)$, and use the homogeneity of the cone metric. For the second, see \cite[p. 51]{Kapovitch-Petrunin-Alexander}.
\end{proof}

We now consider $\PP(X)$, with $1<p<\infty$. Observe that $\PP(X)$ need not be an Alexandrov space; however, it is a compact geodesic space. For $\delta_x\in \PP(X)$, we may therefore consider $\mathfrak{S}_{\delta_x}$, the set of all constant-speed geodesics of arbitrary speed starting at $\delta_x$, defined on some interval $[0,\tau]$, with $\tau>0$. We include the constant geodesics. Unlike the inner cone in Section~\ref{sec:atomic-tools}, the tangent space considered here is constructed from one-sided geodesics. For $\gamma_1,\gamma_2\in \mathfrak{S}_{\delta_x}$, put

\[d_{\mathfrak{S}_{\delta_x}}(\gamma_1,\gamma_2)= \lim_{t\downarrow 0}\frac{W_p(\gamma_1(t),\gamma_2(t))}{t},\]

provided the limit exists.

Our first lemma is that this limit is well-defined; the lemma serves as an extension, at Dirac measures, of the $p=2$ result by Ohta, see \cite[Theorem 3.6, part (i)]{ohta-gradient-flows-on-wasserstein-spaces}. For a geodesic $\gamma \colon I\rightarrow \PP(X)$, in what follows we write $\gamma_t$ for its evaluation at time $t\in I$.

For $x\in X$ and $\tau>0$, put $\mathrm{Geo}^{\tau}_{x}(X)$ to be the set consisting of all constant-speed minimizing geodesics $\eta\colon [0,\tau]\rightarrow X$ such that $\eta(0)=x$. We endow it with the compact-open topology, or equivalently, the metric of uniform convergence. Note that $\mathrm{Geo}^{\tau}_{x}(X)$ is compact by the Arzel\`a--Ascoli theorem, since the speeds of its geodesics are bounded by $\operatorname{diam}(X)/\tau$ and it is closed under uniform convergence.

\begin{lemma}
\label{distance of derivatives}
Fix $x\in X$.
Then, for any two geodesics $\gamma_1,\gamma_2$ starting at $\delta_x$ in $\PP(X)$, the limit
\[\lim_{t\downarrow 0}\frac{W_p(\gamma_{1,t},\gamma_{2,t})}{t}\]
exists and is well defined.
\end{lemma}

\begin{proof}
For $p=2$, as mentioned, this result is a consequence of \cite[Theorem 3.6]{ohta-gradient-flows-on-wasserstein-spaces}. We now show how to extend to the more general case. First, restrict $\gamma_1$ and $\gamma_2$ to a common interval $[0,\tau]$, with $\tau>0$.

Find $\nu_1,\nu_2$ both in $\PP(\mathrm{Geo}^{\tau}_{x}(X))$ so that $(e_t)_{\#}\nu_1= \gamma_{1,t}$ and $(e_t)_{\#}\nu_2=\gamma_{2,t}$. Hence, for any $\pi \in \Pi(\nu_1,\nu_2)$ and $t\in[0,\tau]$, $(e_t,e_t)_{\#}\pi\in \Pi(\gamma_{1,t},\gamma_{2,t})$. Thus,

\[W_p^p(\gamma_{1,t},\gamma_{2,t})\leq \inf_{\pi\in \Pi(\nu_1,\nu_2)}\int_{(\mathrm{Geo}^{\tau}_{x}(X))^2} d^p(\eta_1(t),\eta_2(t))d\pi(\eta_1,\eta_2).\]

We shall establish equality. To that end, let $\pi_t\in \Pi(\gamma_{1,t},\gamma_{2,t})$ be an optimal plan. Recall that $(e_t)_{\#}\nu_i=\gamma_{i,t}$ for $i=1,2$. Hence, by a gluing argument (see, for example, \cite[Lemma 3.12]{gigli-ambrosio}), there exists $\beta_t \in \Pi(\nu_1,\nu_2)$ such that 
\[(e_t\circ \pi^1,e_t\circ \pi^2)_{\#}\beta_t= \pi_t.\]
Here $\pi^1,\pi^2$ denote the two coordinate projections of $(\mathrm{Geo}^{\tau}_{x}(X))^2$.
Using $\beta_t$ as a competitor yields
\[W^p_p(\gamma_{1,t},\gamma_{2,t})\geq \inf_{\pi \in \Pi(\nu_1,\nu_2)}\int d^p(\eta_1(t),\eta_2(t))d\pi.\]
Therefore, we have equality:
\begin{equation}\label{eq:alex-dynamic-cost}
W_p^p(\gamma_{1,t},\gamma_{2,t})
=
\inf_{\pi\in\Pi(\nu_1,\nu_2)}
\int d^p(\eta_1(t),\eta_2(t))d\pi.
\end{equation}

Recall that Alexandrov spaces with curvature bounded below satisfy property $(U)$ in the terminology of \cite[Section 10.1]{differentiation-in-metric-spaces-Lytchak}. Thus, for every $\epsilon>0$, we may use \cite[Proposition 6.2]{differentiation-in-metric-spaces-Lytchak}\footnote{Note that what we essentially show is that property $(A)$ at $\delta_x$ is satisfied, using the terminology in \cite{differentiation-in-metric-spaces-Lytchak}.} to see that there exists a $\rho>0$ such that for all $\eta_1,\eta_2\in \mathrm{Geo}^{\tau}_{x}(X)$ and all $0<t\leq \rho$,
\begin{equation}\label{eq:alex-uniform-velocity-comparison}
\left|\frac{d(\eta_1(t),\eta_2(t))}{t}
-d_{T_xX}(\eta_1^+(0),\eta_2^+(0))\right|
\leq \frac{\epsilon}{2}.
\end{equation}

Indeed, put $L=\max\{1,\operatorname{diam}(X)/\tau\}$. If $\eta_1,\eta_2$ have positive speeds $c_1,c_2$, respectively, then $c_1,c_2\leq L$. Applying \cite[Proposition 6.2]{differentiation-in-metric-spaces-Lytchak} with $\epsilon/(2L)$ to their unit-speed reparametrizations at times $c_1t$ and $c_2t$ (interchanging the two geodesics if necessary), we obtain, for all sufficiently small $t>0$,
\[
\left|d(\eta_1(t),\eta_2(t))
-d_{T_xX}(t\eta_1^+(0),t\eta_2^+(0))\right|
\leq \frac{\epsilon}{2L}\max\{c_1t,c_2t\}
\leq \frac{\epsilon t}{2},
\]
where the choice of sufficiently small $t$ is independent of $\eta_1,\eta_2$. By the homogeneity of the cone metric, this gives \eqref{eq:alex-uniform-velocity-comparison}. If one of the geodesics is constant, the left-hand side of \eqref{eq:alex-uniform-velocity-comparison} is zero.

In particular, for all $0<s,t\leq \rho$,
\[\left|\frac{d(\eta_1(t),\eta_2(t))}{t}-\frac{d(\eta_1(s),\eta_2(s))}{s}\right|\leq \epsilon,\]
uniformly over all $\eta_1,\eta_2\in \mathrm{Geo}^{\tau}_{x}(X)$. Using Minkowski's inequality and taking infima, this implies
\[\left|\frac{W_p(\gamma_{1,t},\gamma_{2,t})}{t}-\frac{W_p(\gamma_{1,s},\gamma_{2,s})}{s}\right|\leq\epsilon.\]
Consequently, by the Cauchy criterion for functions and completeness of $\mathbb{E}$, we get that the desired limit exists and is well defined.
\end{proof}

With this lemma in hand, we make the following definition.

\begin{definition}
If $X$ is a compact Alexandrov space, and $x\in X$, we define an equivalence relation $\sim$ on $\mathfrak{S}_{\delta_x}$ by declaring $\gamma_1\sim \gamma_2$ iff $d_{\mathfrak{S}_{\delta_x}}(\gamma_1,\gamma_2)=0$. Then, we define the uncompleted tangent space at $\delta_x$, denoted by $\mathrm{T}'_{\delta_{x}}\PP(X)$, to be the set of equivalence classes $[\gamma]$, where $\gamma \in \mathfrak{S}_{\delta_x}$.  

\end{definition}

It is easy to check that $d_{\mathfrak{S}_{\delta_x}}$ is a pseudo-metric and induces a natural distance function $d_{T'_{\delta_x}\PP(X)}$ on $T'_{\delta_{x}}\PP(X)$; namely $d_{T'_{\delta_x}\PP(X)}([\gamma_1],[\gamma_2])=d_{\mathfrak{S}_{\delta_x}}(\gamma_1,\gamma_2)$. We call the completed space, $T_{\delta_{x}}\PP(X)$, the tangent space at $\delta_x$. If $\gamma$ is a geodesic starting at $\delta_x$, then we denote by $\gamma^{+}(0)$ its equivalence class $[\gamma]$.

The above discussions should all be compared with \cite[pp. 51--52]{Kapovitch-Petrunin-Alexander}. 
Now, we require a few lemmas. We define a map $\varphi_{x,\tau}\colon \mathrm{Geo}_x^{\tau}(X)\rightarrow T_xX$ by $\varphi_{x,\tau}(\gamma)=\gamma^{+}(0)$.

\begin{lemma}
\label{properties-of-map-from-geo-to-tangent-cone}
\begin{enumerate}
    \item For every $x\in X$, $\tau>0$, $\varphi_{x,\tau}$ is continuous.
    \item If $\nu\in \PP(\mathrm{Geo}_{x}^{\tau}(X))$ then $(\varphi_{x,\tau})_{\#}\nu\in \PP(T_xX)$.
    \item For $x\in X$, $\tau>0$, $\varphi_{x,\tau}$ is injective.
\end{enumerate}

\end{lemma}
In fact, we will not need the full force of $(1)$; we shall only require that $\varphi_{x,\tau}$ is measurable.

\begin{proof}

The first part of the lemma follows from \eqref{eq:alex-uniform-velocity-comparison}; see also \cite[Corollary 6.3]{differentiation-in-metric-spaces-Lytchak}. Indeed, if $\eta_j\to\eta$ in $\mathrm{Geo}_x^\tau(X)$, then for every $\epsilon>0$, we may fix a sufficiently small $t>0$ such that
\[
d_{T_xX}(\varphi_{x,\tau}(\eta_j),\varphi_{x,\tau}(\eta))
\leq \frac{d(\eta_j(t),\eta(t))}{t}+\epsilon
\]
for all $j$. Taking the limit superior as $j\to\infty$ and then letting $\epsilon\downarrow 0$ gives the desired continuity.

We now verify $(2)$: Observe that $|\eta^+(0)|=d(x,\eta(\tau))/\tau$ for all $\eta\in\mathrm{Geo}_x^\tau(X)$. Thus,
\[
W_p^p(\delta_o,(\varphi_{x,\tau})_{\#}\nu)=\int_{T_xX}|v|^p\,d(\varphi_{x,\tau})_{\#}\nu(v)
\leq \left(\frac{\operatorname{diam}(X)}{\tau}\right)^p<\infty.
\]
This gives $(2)$. The first part of Proposition \ref{geodesics-in-alex-spaces} yields $(3)$.
\end{proof}

\begin{remark}
Note that $T_xX$ is not compact. However, it is complete and separable.
\end{remark}
\begin{lemma}
\label{tangent-spaces-at-dirac-deltas}

Let $X$ be a compact Alexandrov space. Fix $x\in X$, and $1<p<\infty$. Then there exists an isometry $T_{\delta_{x}}\PP(X)\cong \PP(T_xX)$.
\end{lemma}
\begin{proof}
Since $T_{\delta_x}\PP(X)$ is the completion of $T_{\delta_x}'\PP(X)$, it suffices to define an isometric embedding on $T_{\delta_x}'\PP(X)$ with dense image. To that end, consider $[\gamma]\in T_{\delta_x}'\PP(X)$. Then, $\gamma\colon [0,\tau]\rightarrow \PP(X)$ is a geodesic starting at $\delta_x$. Being a geodesic in $\PP(X)$, there exists a $\nu \in \PP(\mathrm{Geo}_x^{\tau}(X))$ such that $(e_t)_{\#}\nu=\gamma_{t}$. Now define $\zeta \colon T'_{\delta_x}\PP(X)\rightarrow \PP(T_xX)$ by $\zeta([\gamma])= (\varphi_{x,\tau})_{\#}\nu$.

We show that this map is well defined. What is more, the proof of Lemma \ref{distance of derivatives} can be used to establish that the map is an isometric embedding. For this, consider two geodesics $\gamma_1,\gamma_2$ starting at $\delta_x$. As before, restrict them to a common interval $[0,\tau]$, and let $\nu_1,\nu_2\in\PP(\mathrm{Geo}_x^\tau(X))$ be corresponding dynamical plans. Note that restricting a geodesic to a smaller initial time interval does not change its initial velocity. Put $\lambda_i=(\varphi_{x,\tau})_{\#}\nu_i$, for $i=1,2$.

By the same gluing argument as in the proof of Lemma \ref{distance of derivatives}, applied to $\varphi_{x,\tau}$ instead of $e_t$, we have
\[
W_{p,T_xX}^p(\lambda_1,\lambda_2)
=
\inf_{\pi\in\Pi(\nu_1,\nu_2)}
\int d_{T_xX}^p(\eta_1^+(0),\eta_2^+(0))d\pi.
\]
Here $W_{p,T_xX}$ denotes the $p$-Wasserstein distance on $\PP(T_xX)$.

Hence, by \eqref{eq:alex-uniform-velocity-comparison} and Minkowski's inequality, for every $\epsilon>0$ and all sufficiently small $t>0$,
\[
\left|
\left(\int \frac{d^p(\eta_1(t),\eta_2(t))}{t^p}d\pi\right)^{1/p}
-\left(\int d_{T_xX}^p(\eta_1^+(0),\eta_2^+(0))d\pi\right)^{1/p}
\right|
\leq \epsilon
\]
uniformly over all $\pi\in\Pi(\nu_1,\nu_2)$. Taking infima and using \eqref{eq:alex-dynamic-cost}, we get that
\[
\left|\frac{W_p(\gamma_{1,t},\gamma_{2,t})}{t}
-W_{p,T_xX}(\lambda_1,\lambda_2)\right|
\leq\epsilon.
\]
Consequently,
\[
d_{\mathfrak{S}_{\delta_x}}(\gamma_1,\gamma_2)
=
W_{p,T_xX}((\varphi_{x,\tau})_{\#}\nu_1,
(\varphi_{x,\tau})_{\#}\nu_2).
\]
Thus $\zeta$ is well defined and is an isometric embedding.

Hence, since $\PP(T_xX)$ is complete, we have an isometric embedding $\zeta\colon T_{\delta_x}\PP(X)\hookrightarrow \PP(T_xX)$. We now verify that the image of $\zeta$ is dense in $\PP(T_xX)$:

Since $T_xX$ is an Alexandrov space, it is separable. Therefore, $\PP(T_xX)$ is separable too. Moreover, finitely supported measures are dense in $\PP(T_xX)$. It remains to show that all finitely supported measures in $\PP(T_xX)$ can be approximated by elements in the image of $\zeta$.

We first prove the following assertion. 

\textbf{Assertion.} Put $\mu =\sum_{j=1}^{N} a_j\delta_{\gamma_j^{+}(0)}$, where $a_j\geq 0$, $\sum_{j=1}^{N}a_j=1$ and each $\gamma_j$ is a geodesic starting at $x$. Then $\mu \in \zeta(T'_{\delta_x}\PP(X))$.

To verify the assertion, first observe that $\gamma_{j}^{+}(0)\in \bigcup_{\tau>0}\varphi_{x,\tau}(\mathrm{Geo}_{x}^{\tau}(X))$. Hence for each $j=1,2,\cdots, N$, there exists a $\tau_j>0$, and $\eta_j\in \mathrm{Geo}_x^{\tau_j}(X)$, for which $\varphi_{x,\tau_j}(\eta_j)=\gamma_j^{+}(0)$. Put $\tau$ to be the minimum of all the $\tau_j$. Then $\tau>0$. Restrict each $\eta_j$ to $[0,\tau]$. Put $\nu = \sum_{j=1}^{N}a_j\delta_{\eta_j}$. Define $\gamma_t=(e_t)_{\#}\nu$. Observe that, since $\sum_{j=1}^{N}a_j=1$, $(e_0)_{\#}\nu = \delta_x$. Thus, $(e_0,e_\tau)_{\#}\nu$ is optimal, since its first marginal is a Dirac measure. It follows that $\gamma_t$ is a geodesic. Consequently, $\gamma^{+}(0)\in T'_{\delta_{x}}\PP(X)$, and it is straightforward to see that $\zeta(\gamma^{+}(0))=\mu$; this verifies the assertion.

Having verified the assertion, let $\mu \in \PP(T_xX)$ be a finitely supported measure. So in particular, $\mu= \sum_{j=1}^{N}a_j\delta_{v_j}$, where each $v_j\in T_xX$. Since $\mu$ is a probability measure, $\sum_{j=1}^{N}a_j=1$. Now, let $\epsilon>0$. It is easy find geodesics $\gamma_j$ in $X$ starting at $x$ such that $d_{T_xX}(v_j,\gamma_j^{+}(0))<\epsilon$. Consider $\sum_{j=1}^{N} a_j\delta_{\gamma_j^{+}(0)}$. By the assertion, $\sum_{j=1}^{N}  a_j\delta_{\gamma_j^{+}(0)} \in \zeta(T'_{\delta_x}\PP(X))$. Since $\delta_{(v_j,\gamma_j^{+}(0))}\in \Pi(\delta_{v_j},\delta_{\gamma_j^{+}(0)})$, it follows that \[\sum_{j=1}^{N} a_j \delta_{(v_j,\gamma_j^{+}(0))}\in\Pi(\mu,\sum_{j=1}^{N} a_j\delta_{\gamma_j^{+}(0)}).\] Hence,
\[
W_{p,T_xX}^p\left(\mu,\sum_{j=1}^{N}  a_j\delta_{\gamma_j^{+}(0)}\right)
\leq \sum_{j=1}^{N}  a_jd_{T_xX}^p(v_j,\gamma_j^+(0))
<\epsilon^p.
\]
Thus, $\mu\in \overline{\zeta(T'_{\delta_x}\PP(X))}$.

Since $\zeta$ is an isometric embedding and $T_{\delta_x}\PP(X)$ is complete, its image is closed in $\PP(T_xX)$. Since its image is dense in $\PP(T_xX)$, $\zeta$ must be a surjective isometry.

\end{proof}

We can now prove Theorem \ref{alex:application}.

\begin{proof}[Proof of Theorem \ref{alex:application}]
Let $\Phi \colon \PP(X)\rightarrow \PP(Y)$ be an isometry. If either $X$ or $Y$ is a singleton, then its Wasserstein space is a singleton, and hence so is the other base space. In this case the result is immediate. Thus we may assume that $X$ and $Y$ are both compact Alexandrov spaces with positive dimension.

Equip $X$ and $Y$ with their Hausdorff measures in their respective dimensions. Recall that Alexandrov spaces are non-branching \cite[Section 2.7]{BGP92}, and their Hausdorff measures satisfy the measure contraction property \cite[Proposition 2.8]{Oht07}, hence are qualitatively non-degenerate (see \cite{cav-hues15}). Therefore they have good transport behaviour for every $1<p<\infty$ by \cite[Theorem 5.8]{Kel17}; see also \cite[Example 2.10]{SR22}.

By \cite[Corollary 3.8]{SR22}, there exists an isometry $g_0\colon X\rightarrow Y$. By \cite[Theorem A]{SR22}, the self-isometry $(g_0^{-1})_{\#}\circ\Phi$ preserves Dirac measures. Thus $\Phi$ maps $\DD(X)$ onto $\DD(Y)$, and there exists an isometry $g\colon X\rightarrow Y$ such that $g_{\#}= \Phi$ on Dirac measures. Consider $\Psi=(g^{-1})_{\#}\circ \Phi$, which is an isometry that fixes $\DD(X)$ pointwise. Since $X$ is an Alexandrov space, recall as mentioned in the beginning of the section, $\mathcal{R}(X)$ is dense in $X$. In particular, we may pick any $x\in \mathcal{R}(X)$. By definition of a regular point, $T_xX$ is isometric to $\mathbb{E}^n$, where $n=\dim(X)>0$. The map $\Psi$ induces an isometry $\Psi_{*,\delta_x}\colon T_{\delta_x}\PP(X)\rightarrow T_{\delta_x}\PP(X)$, given by $\Psi_{*,\delta_x}[\gamma]=[\Psi \circ \gamma]$, and then extending. Indeed, composition with $\Psi$ preserves $d_{\mathfrak{S}_{\delta_x}}$, and composition with $\Psi^{-1}$ induces the inverse isometry.

By Lemma \ref{tangent-spaces-at-dirac-deltas}, we may consider the isometry $\zeta \colon T_{\delta_x}\PP(X)\rightarrow \PP(T_xX)$ constructed there. Since $x$ is a regular point, $\PP(T_xX)\cong \PP(\mathbb{E}^n)$.
Hence, by \cite{GTV22} for $p\neq 2$ and \cite{Klo10} for $p=2$ (or directly by Proposition \ref{riem:recognition} for all $1<p<\infty$), we see that $\zeta \circ \Psi_{*,\delta_x}\circ \zeta^{-1}$ preserves $\mathcal{A}_2(T_xX)$. We show that this implies $\Psi$ preserves $\mathcal{A}_2(X)$. To that end, let $\mu= a_1\delta_{x_1}+a_2\delta_{x_2} \in \mathcal{A}_2(X)$, where $x_1\neq x_2$, $a_i>0$ and $a_1+a_2=1$. Let $\eta_i$ be a geodesic from $x$ to $\eta_i(1)=x_i$, $i=1,2$. Put $\nu = a_1\delta_{\eta_1}+a_2\delta_{\eta_2}.$ Then, consider $\gamma_t=(e_t)_{\#}\nu$, and notice that $\gamma_1=\mu$ and $\gamma_0=\delta_x$. Thus, $(e_0,e_1)_{\#}\nu$ is optimal; hence, $\gamma$ is a geodesic. Observe further that, since $\varphi_{x,1}$ is injective, we must have $\eta_1^{+}(0)\neq \eta_2^{+}(0)$. Therefore, $\zeta([\gamma])\in \mathcal{A}_2(T_xX)$. Consider $\Psi \circ \gamma$. This is a geodesic starting at $\delta_x$ (recall, $\Psi(\delta_x)=\delta_x$). Since $\Psi \circ \gamma$ is a geodesic in $\PP(X)$, there exists a $\nu^2\in \PP(\mathrm{Geo}_x^1(X))$ such that $(e_t)_{\#}\nu^2=\Psi(\gamma_t)$. Since $\zeta([\gamma])\in \mathcal{A}_2(T_xX)$, and $\zeta \circ \Psi_{*,\delta_x}\circ \zeta^{-1}$ preserves $\mathcal{A}_2(T_xX)$, it follows that
\[
(\varphi_{x,1})_{\#}\nu^2
=\zeta([\Psi\circ\gamma])
=(\zeta\circ\Psi_{*,\delta_x}\circ\zeta^{-1})(\zeta([\gamma]))
\in\mathcal{A}_2(T_xX).
\]
Since $\varphi_{x,1}$ is injective, $\varphi_{x,1}^{-1}(\supp((\varphi_{x,1})_{\#}\nu^2))$ contains at most 2 elements. Moreover, this set is closed, being finite, and has full $\nu^2$-measure. In particular, $\supp(\nu^2)$ contains at most 2 elements. Now observe that
\[((e_1)_{\#}\nu^2)(e_1(\supp\nu^2))=1.\]
Since $e_1(\supp\nu^2)$ is closed with full measure, 
\[\supp((e_1)_{\#}\nu^2)\subseteq e_1(\supp\nu^2).\]
Therefore, $\supp((e_1)_{\#}\nu^2)$ contains at most 2 elements. However, this means that $\supp(\Psi(\mu))$ contains at most 2 elements. If the support contained 1 element, so $\Psi(\mu)=\delta_z$ for some $z\in X$, then $\Psi(\mu)=\delta_z=\Psi(\delta_z)$, which by injectivity of $\Psi$ would imply that $\mu=\delta_z$, a contradiction. Hence $|\supp(\Psi(\mu))|=2$ and $\Psi(\mu)\in \mathcal{A}_2(X)$. Applying the same argument to $\Psi^{-1}$ we get that $\Psi(\mathcal{A}_2(X))=\mathcal{A}_2(X)$. Since $X$ is compact, it admits no non-trivial Euclidean metric factor. By Theorem \ref{thm:reduction}, $\Psi=h_{\#}$ for some isometry $h\colon X\rightarrow X$. Since $\Psi$ fixes all Dirac measures, $h=\mathrm{id}_X$, and hence $\Psi=\mathrm{id}_{\PP(X)}$. Thus, $\Phi=g_{\#}$, and the uniqueness of $g$ is obvious.
\end{proof}

\section{Equivalence of Equivariant Convergence}\label{sec:equivariant}

In this section, we will prove Corollary ~\ref{appl:equivariant-convergence-equivalence}.
First, we recall that if $X$ is a compact metric space, then so is
$\mathrm{Isom}(X)$ with the compact-open topology. This topology can be
metrized with the uniform metric, with which we shall henceforth endow
$\mathrm{Isom}(X)$. Observe that for $g,h\in\mathrm{Isom}(X)$,
\[
 \sup_{\mu\in\PP(X)}W_p(g_{\#}\mu,h_{\#}\mu)=\sup_{x\in X}d(gx,hx).
\]
Indeed, the coupling $(g,h)_{\#}\mu$ gives one inequality and considering
Dirac measures gives the other. Thus the push-forward map is an isometric
group embedding and, in particular, takes closed subgroups to closed subgroups. For good references on equivariant Gromov--Hausdorff convergence, we refer the reader to \cite{fukaya-metric-riemannian-geometry,hausdorff-convergence-fukaya,Rongs-handbook}.

We begin with a (known and simple) lemma. For completeness, we provide a proof.

\begin{lemma}
\label{eGH-convergence-of-base-implies-eGH-convergence-of-Wasserstein-space}

Let $X$ and $Y$ be compact metric spaces, and let $G_{X}$ and $G_{Y}$ be
closed subgroups of $\mathrm{Isom}(X)$ and $\mathrm{Isom}(Y)$, respectively.
For $\epsilon>0$, an $\epsilon$-equivariant Gromov--Hausdorff approximation
$(f\colon X\rightarrow Y, \theta\colon G_{X}\rightarrow G_{Y},\psi\colon G_{Y}\rightarrow G_{X})$
with $f$ Borel measurable induces a $2\epsilon$-equivariant Gromov--Hausdorff
approximation $(f_{\#},\theta_{\#},\psi_{\#})$ between $(\PP(X),G_{X}^{\#})$
and $(\PP(Y),G_{Y}^{\#})$.

Hence if $(X_i,G_i)\rightarrow_{eGH}(X,G)$, then
$(\PP(X_i),G_i^{\#})\rightarrow_{eGH}(\PP(X),G^{\#})$.
Here, $X_i$ and $X$ are assumed to be compacta.
\end{lemma}

\begin{proof}
Let $\mu,\nu\in\PP(X)$ and $\pi\in\Pi(\mu,\nu)$. Then
\[
 W_p(f_{\#}\mu,f_{\#}\nu)\leq
 \left(\int d_{Y}(f(x),f(y))^p\,d\pi\right)^{1/p}.
\]
Since $f$ is $\epsilon$-distance preserving,
\[
 \left(\int d_{Y}(f(x),f(y))^p\,d\pi\right)^{1/p}
 \leq\left(\int (d_{X}(x,y)+\epsilon)^p\,d\pi\right)^{1/p}.
\]
Minkowski gives
\[
 \left(\int (d_{X}(x,y)+\epsilon)^p\,d\pi\right)^{1/p}
 \leq\left(\int d_{X}(x,y)^p\,d\pi\right)^{1/p}+\epsilon.
\]
Since $\pi$ is an arbitrary coupling,
\[
 W_p(f_{\#}\mu,f_{\#}\nu)\leq W_p(\mu,\nu)+\epsilon.
\]

For the other inequality, let $\beta$ be an optimal coupling of
$f_{\#}\mu$ and $f_{\#}\nu$. By the gluing lemma~\cite[Lemma~3.12]{gigli-ambrosio},
there exists $\pi\in\Pi(\mu,\nu)$ such that $(f\times f)_{\#}\pi=\beta$.
Using $d_X(x,y)\leq d_Y(f(x),f(y))+\epsilon$ in the same argument gives
\[
 W_p(\mu,\nu)\leq\left(\int d_X(x,y)^p\,d\pi\right)^{1/p}
 \leq W_p(f_{\#}\mu,f_{\#}\nu)+\epsilon.
\]

We now verify that $f_{\#}$ is $2\epsilon$-surjective. To that end, notice
that since $f$ is $\epsilon$-surjective, for every $y\in Y$ there exists
an $x\in X$ such that $d_{Y}(f(x),y)\leq\epsilon$.
Let $\nu\in\PP(Y)$. Assume first that $\nu$ is a finitely supported
probability measure, say $\nu=\sum_{i=1}^n a_i\delta_{y_i}$, where
$a_i\geq 0$ and $\sum_i a_i=1$. For each $i$, there exists an $x_i\in X$
such that $d_{Y}(f(x_i),y_i)\leq\epsilon$. Put $\mu=\sum_i a_i\delta_{x_i}$.
Then $f_{\#}\mu=\sum_i a_i\delta_{f(x_i)}$. This implies that
$W_p(f_{\#}\mu,\nu)\leq\epsilon$. The general case follows by approximating
$\nu$ within $\epsilon$ by a finitely supported probability measure and
applying the triangle inequality.

For the almost equivariance property, simply put
$\theta_{\#}(g_{\#})=(\theta(g))_{\#}$ and
$\psi_{\#}(\lambda_{\#})=(\psi(\lambda))_{\#}$. Indeed, for $\mu\in\PP(X)$ and $g\in G_X$,
\[
 W_p(f_{\#}(g_{\#}\mu),\theta(g)_{\#}(f_{\#}\mu))
 \leq\sup_{x\in X}d_Y(f(gx),\theta(g)f(x))\leq\epsilon,
\]
and similarly for $\psi$. For the last assertion, note that the approximations
can be chosen with $f$ Borel measurable and with errors tending to zero
(see, for example,~\cite{alattar}).
\end{proof}

Now we come to the main lemma.

\begin{lemma}
\label{equivariantly-isometric-waserstein-spaces}
Let $X,Y$ be compact finite-dimensional Alexandrov spaces with curvature
bounded from below, and let $G_X,G_Y$ be closed subgroups of
$\mathrm{Isom}(X)$ and $\mathrm{Isom}(Y)$, respectively.
If $(\PP(X),G_{X}^{\#})$ and $(\PP(Y),G_{Y}^{\#})$ are equivariantly
isometric, then so are $(X,G_{X})$ and $(Y,G_{Y})$.
\end{lemma}

\begin{proof}
By hypothesis, there exist a metric isometry $\Phi\colon\PP(X)\rightarrow\PP(Y)$
and an isomorphism $\Theta\colon G_{X}^{\#}\rightarrow G_{Y}^{\#}$ such that
for any $g\in G_{X}$, $\Phi\circ g_{\#}=\Theta(g_{\#})\circ\Phi$.
By Theorem~\ref{alex:application}, there exists an isometry
$F\colon X\rightarrow Y$ such that $F_{\#}=\Phi$.
Again by Theorem~\ref{alex:application}, the push-forward maps from
$\mathrm{Isom}(X)$ to $\mathrm{Isom}(\PP(X))$ and from $\mathrm{Isom}(Y)$
to $\mathrm{Isom}(\PP(Y))$ (denoted by $\#$ in both cases) are isomorphisms.
Hence $\Theta$ ``lifts'' to an isomorphism $\theta\colon G_{X}\rightarrow G_{Y}$
such that for $g\in G_{X}$, $\theta(g)_{\#}=\Theta(g_{\#})$.
It is easy to see that we therefore obtain
$F\circ g=\theta(g)\circ F$.
\end{proof}

With these preparations out of the way, we can now prove the corollary.

\begin{proof}[Proof of Corollary~\ref{appl:equivariant-convergence-equivalence}]
The implication $(2)\implies (1)$ follows immediately from
Lemma~\ref{eGH-convergence-of-base-implies-eGH-convergence-of-Wasserstein-space}.
We shall establish $(1)\implies (2)$. To that end, observe that
$\PP(X_i)$ and $\PP(X)$ are isometrically rigid by Theorem~\ref{alex:application}.
Thus, by the uniform metric identity at the beginning of this section,
the push-forward maps are isometric group isomorphisms. Hence there exist
unique closed subgroups $G_i$ of $\mathrm{Isom}(X_i)$ and $G$ of
$\mathrm{Isom}(X)$ such that $G_i^{\#}=H_i$ and $G^{\#}=H$.

We shall verify that $(X_i,G_i)\rightarrow_{eGH}(X,G)$. Assume for the
sake of obtaining an absurdity that this is not the case. Then there exists
a $\delta>0$ such that, up to a subsequence,
$d_{eGH}((X_i,G_i),(X,G))\geq\delta$. Here, $d_{eGH}$ denotes the
equivariant Gromov--Hausdorff distance. Gromov's precompactness theorem and
stability of the lower curvature bound imply that, up to a further
subsequence, $X_i\rightarrow_{GH}X'$ for some compact Alexandrov space
$X'$ of dimension at most $n$. Standard properties of equivariant Gromov--Hausdorff convergence imply that
up to a further subsequence, there exists a closed subgroup $G'$ of
$\mathrm{Isom}(X')$ for which $(X_i,G_i)\rightarrow_{eGH}(X',G')$.

By Lemma~\ref{eGH-convergence-of-base-implies-eGH-convergence-of-Wasserstein-space},
$(\PP(X_i),H_i)\rightarrow_{eGH}(\PP(X'),(G')^{\#})$. Uniqueness of limits
implies that $(\PP(X'),(G')^{\#})$ and $(\PP(X),H)$ are equivariantly
isometric. By Lemma~\ref{equivariantly-isometric-waserstein-spaces},
$(X',G')$ and $(X,G)$ are equivariantly isometric, contradicting
$d_{eGH}((X_i,G_i),(X,G))\geq\delta$.
\end{proof}

\newpage

\small{\section*{Acknowledgements}
We thank Fernando Galaz-Garc\'{\i}a, Alexander Lytchak and Jaime Santos-Rodr\'iguez for discussions over the years. The third author thanks Ehrhard Behrends for sharing a copy of his 1976 article \cite{Beh76}. 
The authors used ChatGPT (OpenAI) to explore proof strategies,
refine arguments, search the literature, and revise the manuscript.
They take full responsibility for the mathematical content
and the final text.

M. Alattar acknowledges support from the Department of Pure Mathematics and Mathematical Statistics (DPMMS) at the University of Cambridge.}

\bibliographystyle{alpha}
\bibliography{main}

@article{BGP92,
  author  = {Burago, Yu. D. and Gromov, M. L. and Perel'man, G. Ya.},
  title   = {{A. D. Alexandrov} spaces with curvature bounded below},
  journal = {Russian Math. Surveys},
  volume  = {47},
  number  = {2},
  pages   = {1--58},
  year    = {1992},
  doi     = {10.1070/RM1992v047n02ABEH000877},
  url     = {https://doi.org/10.1070/RM1992v047n02ABEH000877}
}

@article{Oht07,
    AUTHOR = {Ohta, Shin-ichi},
     TITLE = {On the measure contraction property of metric measure spaces},
   JOURNAL = {Comment. Math. Helv.},
    VOLUME = {82},
    NUMBER = {4},
      YEAR = {2007},
     PAGES = {805--828},
       DOI = {10.4171/CMH/110},
       URL = {https://doi.org/10.4171/CMH/110},
}

@article{Kel17,
    AUTHOR = {Kell, Martin},
     TITLE = {Transport maps, non-branching sets of geodesics and measure rigidity},
   JOURNAL = {Adv. Math.},
    VOLUME = {320},
      YEAR = {2017},
     PAGES = {520--573},
       DOI = {10.1016/j.aim.2017.09.003},
       URL = {https://doi.org/10.1016/j.aim.2017.09.003},
}

@article{Lis07,
    AUTHOR = {Lisini, Stefano},
     TITLE = {Characterization of absolutely continuous curves in {Wasserstein} spaces},
   JOURNAL = {Calc. Var. Partial Differential Equations},
    VOLUME = {28},
    NUMBER = {1},
      YEAR = {2007},
     PAGES = {85--120},
       DOI = {10.1007/s00526-006-0032-2},
       URL = {https://doi.org/10.1007/s00526-006-0032-2},
}

@book{Bil99,
    AUTHOR = {Billingsley, Patrick},
     TITLE = {Convergence of Probability Measures},
   EDITION = {2},
    SERIES = {Wiley Series in Probability and Statistics},
 PUBLISHER = {John Wiley \& Sons},
   ADDRESS = {New York},
      YEAR = {1999},
      ISBN = {978-0-471-19745-4},
       DOI = {10.1002/9780470316962},
       URL = {https://doi.org/10.1002/9780470316962},
}

@article{Beh76,
    AUTHOR = {Behrends, Ehrhard},
     TITLE = {{$L^p$}-{S}truktur in {B}anachr\"aumen},
   JOURNAL = {Studia Math.},
  FJOURNAL = {Polska Akademia Nauk. Instytut Matematyczny. Studia
              Mathematica},
    VOLUME = {55},
      YEAR = {1976},
    NUMBER = {1},
     PAGES = {71--85},
      ISSN = {0039-3223,1730-6337},
   MRCLASS = {46B05},
  MRNUMBER = {402466},
MRREVIEWER = {F.\ Cunningham, Jr.},
       DOI = {10.4064/sm-55-1-71-85},
       URL = {https://doi.org/10.4064/sm-55-1-71-85},
}

@article{BE80,
    AUTHOR = {Behrends, Ehrhard and Evans, Richard},
     TITLE = {Multiplicity theory for {B}oolean algebras of
              {$L\sp{p}$}-projections},
   JOURNAL = {Pacific J. Math.},
  FJOURNAL = {Pacific Journal of Mathematics},
    VOLUME = {87},
      YEAR = {1980},
    NUMBER = {1},
     PAGES = {21--40},
      ISSN = {0030-8730,1945-5844},
   MRCLASS = {46B20 (47B99)},
  MRNUMBER = {590863},
MRREVIEWER = {F.\ Cunningham, Jr.},
       URL = {http://projecteuclid.org/euclid.pjm/1102780312},
}

@article{BK16,
    AUTHOR = {Bertrand, J\'er\^ome and Kloeckner, Beno\^it R.},
     TITLE = {A geometric study of {W}asserstein spaces: isometric rigidity
              in negative curvature},
   JOURNAL = {Int. Math. Res. Not. IMRN},
  FJOURNAL = {International Mathematics Research Notices. IMRN},
      YEAR = {2016},
    NUMBER = {5},
     PAGES = {1368--1386},
      ISSN = {1073-7928,1687-0247},
   MRCLASS = {58C35 (28A33 53C21)},
  MRNUMBER = {3509929},
MRREVIEWER = {Martin\ Kell},
       DOI = {10.1093/imrn/rnv177},
       URL = {https://doi.org/10.1093/imrn/rnv177},
}

@article{CGKS26,
    AUTHOR = {Che, Mauricio and Galaz-Garc\'ia, Fernando and Kerin, Martin
              and Santos-Rodr\'iguez, Jaime},
     TITLE = {Isometric rigidity of metric constructions with respect to
              {W}asserstein spaces},
   JOURNAL = {J. Funct. Anal.},
  FJOURNAL = {Journal of Functional Analysis},
    VOLUME = {290},
      YEAR = {2026},
    NUMBER = {11},
     PAGES = {Paper No. 111415, 47},
      ISSN = {0022-1236,1096-0783},
   MRCLASS = {53C24 (49Q15 49Q22)},
  MRNUMBER = {5039553},
       DOI = {10.1016/j.jfa.2026.111415},
       URL = {https://doi.org/10.1016/j.jfa.2026.111415},
}

@article{FL08,
    AUTHOR = {Foertsch, Thomas and Lytchak, Alexander},
     TITLE = {The de {R}ham decomposition theorem for metric spaces},
   JOURNAL = {Geom. Funct. Anal.},
  FJOURNAL = {Geometric and Functional Analysis},
    VOLUME = {18},
      YEAR = {2008},
    NUMBER = {1},
     PAGES = {120--143},
      ISSN = {1016-443X,1420-8970},
   MRCLASS = {53C23},
  MRNUMBER = {2399098},
       DOI = {10.1007/s00039-008-0652-0},
       URL = {https://doi.org/10.1007/s00039-008-0652-0},
}

@misc{FLS25,
        AUTHOR = {Foertsch, Thomas and Lytchak, Alexander and Soultanis, Elefterios},
         TITLE = {Hilbert space factor of metric spaces},
          YEAR = {2025},
          NOTE = {Preprint},
        EPRINT = {2503.00864},
 ARCHIVEPREFIX = {arXiv},
  PRIMARYCLASS = {math.DG},
           URL = {https://arxiv.org/abs/2503.00864},
}

@article{GTV22,
    AUTHOR = {Geh\'er, Gy\"orgy P\'al and Titkos, Tam\'as and Virosztek,
              D\'aniel},
     TITLE = {The isometry group of {W}asserstein spaces: the {H}ilbertian
              case},
   JOURNAL = {J. Lond. Math. Soc. (2)},
  FJOURNAL = {Journal of the London Mathematical Society. Second Series},
    VOLUME = {106},
      YEAR = {2022},
    NUMBER = {4},
     PAGES = {3865--3894},
      ISSN = {0024-6107,1469-7750},
   MRCLASS = {46E27 (46G12 47B49 54E40 60A10 60B05)},
  MRNUMBER = {4524213},
MRREVIEWER = {Micha\l\ Strzelecki},
       DOI = {10.1112/jlms.12676},
       URL = {https://doi.org/10.1112/jlms.12676},
}

@article{Klo10,
    AUTHOR = {Kloeckner, Beno\^it},
     TITLE = {A geometric study of {W}asserstein spaces: {E}uclidean spaces},
   JOURNAL = {Ann. Sc. Norm. Super. Pisa Cl. Sci. (5)},
  FJOURNAL = {Annali della Scuola Normale Superiore di Pisa. Classe di
              Scienze. Serie V},
    VOLUME = {9},
      YEAR = {2010},
    NUMBER = {2},
     PAGES = {297--323},
      ISSN = {0391-173X,2036-2145},
   MRCLASS = {53C23 (28A33 49Q05)},
  MRNUMBER = {2731158},
MRREVIEWER = {Nicolas\ Juillet},
}

@misc{Len26,
        AUTHOR = {Lenze, David},
         TITLE = {Rigidity of {Wasserstein} spaces over {Riemannian} manifolds},
          YEAR = {2026},
          NOTE = {Preprint},
        EPRINT = {2606.21986},
 ARCHIVEPREFIX = {arXiv},
  PRIMARYCLASS = {math.DG},
           URL = {https://arxiv.org/abs/2606.21986},
}

@misc{Lyt26,
        AUTHOR = {Lytchak, Alexander},
         TITLE = {A question of {Ulam} and a theorem of de {Rham}},
          YEAR = {2026},
          NOTE = {Preprint},
        EPRINT = {2610.00200},
 ARCHIVEPREFIX = {arXiv},
  PRIMARYCLASS = {math.MG},
           URL = {https://arxiv.org/abs/2610.00200},
}

@article{SR22,
    AUTHOR = {Santos-Rodr\'iguez, Jaime},
     TITLE = {On isometries of compact {$L^p$}-{W}asserstein spaces},
   JOURNAL = {Adv. Math.},
  FJOURNAL = {Advances in Mathematics},
    VOLUME = {409},
      YEAR = {2022},
     PAGES = {Paper No. 108632, 21},
      ISSN = {0001-8708,1090-2082},
   MRCLASS = {53C23 (53C21)},
  MRNUMBER = {4469075},
MRREVIEWER = {Tam\'as\ Titkos},
       DOI = {10.1016/j.aim.2022.108632},
       URL = {https://doi.org/10.1016/j.aim.2022.108632},
}

@book{Vil09,
    AUTHOR = {Villani, C\'edric},
     TITLE = {Optimal transport},
    SERIES = {Grundlehren der mathematischen Wissenschaften [Fundamental
              Principles of Mathematical Sciences]},
    VOLUME = {338},
      NOTE = {Old and new},
 PUBLISHER = {Springer-Verlag, Berlin},
      YEAR = {2009},
     PAGES = {xxii+973},
      ISBN = {978-3-540-71049-3},
   MRCLASS = {49-02 (28A75 37J50 49Q20 53C23 58E30)},
  MRNUMBER = {2459454},
MRREVIEWER = {Dario\ Cordero-Erausquin},
       DOI = {10.1007/978-3-540-71050-9},
       URL = {https://doi.org/10.1007/978-3-540-71050-9},
}

@article{HHP25,
    AUTHOR = {Haettel, Thomas and Hoda, Nima and Petyt, Harry},
     TITLE = {{$\ell^p$} metrics on cell complexes},
   JOURNAL = {J. Lond. Math. Soc. (2)},
  FJOURNAL = {Journal of the London Mathematical Society. Second Series},
    VOLUME = {111},
      YEAR = {2025},
    NUMBER = {1},
     PAGES = {Paper No. e70062, 43},
      ISSN = {0024-6107,1469-7750},
   MRCLASS = {57M60 (20F65 20F67 51F30 52A21)},
  MRNUMBER = {4844364},
MRREVIEWER = {Anthony\ Genevois},
       DOI = {10.1112/jlms.70062},
       URL = {https://doi.org/10.1112/jlms.70062},
}

@article{GTV20,
  author  = {Geh{\'e}r, Gy{\"o}rgy P{\'a}l and Titkos, Tam{\'a}s and Virosztek, D{\'a}niel},
  title   = {Isometric study of {Wasserstein} spaces---the real line},
  journal = {Transactions of the American Mathematical Society},
  volume  = {373},
  number  = {8},
  pages   = {5855--5883},
  year    = {2020},
  doi     = {10.1090/tran/8113}
}

@misc{BSTV26,
    AUTHOR = {Balogh, Zolt{\'a}n M. and Str{\"o}her, Eric and
              Titkos, Tam{\'a}s and Virosztek, D{\'a}niel},
     TITLE = {A generic {$p$}-{Wasserstein} space is isometrically rigid},
      YEAR = {2026},
      NOTE = {Preprint},
    EPRINT = {2611.19372},
ARCHIVEPREFIX = {arXiv},
PRIMARYCLASS = {math.MG},
       URL = {https://arxiv.org/abs/2611.19372},
}

@article{Eil41,
    AUTHOR = {Eilenberg, Samuel},
     TITLE = {Ordered topological spaces},
   JOURNAL = {Amer. J. Math.},
  FJOURNAL = {American Journal of Mathematics},
    VOLUME = {63},
      YEAR = {1941},
     PAGES = {39--45},
      ISSN = {0002-9327,1080-6377},
   MRCLASS = {56.0X},
  MRNUMBER = {3201},
MRREVIEWER = {G.\ Birkhoff},
       DOI = {10.2307/2371274},
       URL = {https://doi.org/10.2307/2371274},
}

@article{KTs21,
    AUTHOR = {Kuroda, Masamichi and Tsujie, Shuhei},
     TITLE = {Unit ball graphs on geodesic spaces},
   JOURNAL = {Graphs Combin.},
  FJOURNAL = {Graphs and Combinatorics},
    VOLUME = {37},
      YEAR = {2021},
    NUMBER = {1},
     PAGES = {111--125},
      ISSN = {0911-0119,1435-5914},
   MRCLASS = {05C62 (05C75 51D20)},
  MRNUMBER = {4197369},
MRREVIEWER = {Terry\ A.\ McKee},
       DOI = {10.1007/s00373-020-02231-3},
       URL = {https://doi.org/10.1007/s00373-020-02231-3},
}

@article {geher-tamas-tori-spheres,
    AUTHOR = {Geh\'{e}r, Gy\"{o}rgy P\'{a}l and Titkos, Tam\'{a}s and
              Virosztek, D\'{a}niel},
     TITLE = {Isometric rigidity of {W}asserstein tori and spheres},
   JOURNAL = {Mathematika},
  FJOURNAL = {Mathematika. A Journal of Pure and Applied Mathematics},
    VOLUME = {69},
      YEAR = {2023},
    NUMBER = {1},
     PAGES = {20--32},
      ISSN = {0025-5793,2041-7942},
   MRCLASS = {54E40 (46E27 54E70)},
  MRNUMBER = {4516798},
MRREVIEWER = {Rigoberto\ Vera Mendoza},
       DOI = {10.1112/mtk.12174},
       URL = {https://doi.org/10.1112/mtk.12174},
}

@incollection {Rongs-handbook,
    AUTHOR = {Rong, Xiaochun},
     TITLE = {Convergence and collapsing theorems in {R}iemannian geometry},
 BOOKTITLE = {Handbook of geometric analysis, {N}o. 2},
    SERIES = {Adv. Lect. Math. (ALM)},
    VOLUME = {13},
     PAGES = {193--299},
 PUBLISHER = {Int. Press, Somerville, MA},
      YEAR = {2010},
      ISBN = {978-1-57146-204-6},
   MRCLASS = {53C23 (53C20 53C21)},
  MRNUMBER = {2743443},
MRREVIEWER = {Yu\ Ding},
}

@incollection {fukaya-metric-riemannian-geometry,
    AUTHOR = {Fukaya, Kenji},
     TITLE = {Metric {R}iemannian geometry},
 BOOKTITLE = {Handbook of differential geometry. {V}ol. {II}},
     PAGES = {189--313},
 PUBLISHER = {Elsevier/North-Holland, Amsterdam},
      YEAR = {2006},
      ISBN = {978-0-444-52052-4; 0-444-52052-X},
   MRCLASS = {53C23 (53C20)},
  MRNUMBER = {2194670},
       DOI = {10.1016/S1874-5741(06)80007-5},
       URL = {https://doi.org/10.1016/S1874-5741(06)80007-5},
}

@incollection {hausdorff-convergence-fukaya,
    AUTHOR = {Fukaya, Kenji},
     TITLE = {Hausdorff convergence of {R}iemannian manifolds and its
              applications},
 BOOKTITLE = {Recent topics in differential and analytic geometry},
    SERIES = {Adv. Stud. Pure Math.},
    VOLUME = {18-},
     PAGES = {143--238},
 PUBLISHER = {Academic Press, Boston, MA},
      YEAR = {1990},
      ISBN = {0-12-001018-6},
   MRCLASS = {53C23},
  MRNUMBER = {1145256},
MRREVIEWER = {Viktor\ Schroeder},
       DOI = {10.2969/aspm/01810143},
       URL = {https://doi.org/10.2969/aspm/01810143},
}

@article {alattar,
    AUTHOR = {Alattar, Mohammad},
     TITLE = {Stability and finiteness theorems for {W}asserstein spaces},
   JOURNAL = {Proc. Amer. Math. Soc.},
  FJOURNAL = {Proceedings of the American Mathematical Society},
    VOLUME = {153},
      YEAR = {2025},
    NUMBER = {3},
     PAGES = {1283--1298},
      ISSN = {0002-9939,1088-6826},
   MRCLASS = {53C23 (51K10 53C20)},
  MRNUMBER = {4862163},
MRREVIEWER = {Luis\ Guijarro},
       DOI = {10.1090/proc/17084},
       URL = {https://doi.org/10.1090/proc/17084},
}

@incollection {gigli-ambrosio,
    AUTHOR = {Ambrosio, Luigi and Gigli, Nicola},
     TITLE = {A user's guide to optimal transport},
 BOOKTITLE = {Modelling and optimisation of flows on networks},
    SERIES = {Lecture Notes in Math.},
    VOLUME = {2062},
     PAGES = {1--155},
 PUBLISHER = {Springer, Heidelberg},
      YEAR = {2013},
      ISBN = {978-3-642-32159-7; 978-3-642-32160-3},
   MRCLASS = {49Q20 (35R70 49-01)},
  MRNUMBER = {3050280},
MRREVIEWER = {Luca\ Granieri},
       DOI = {10.1007/978-3-642-32160-3\{_}1}

@article {differentiation-in-metric-spaces-Lytchak,
    AUTHOR = {Lytchak, A.},
     TITLE = {Differentiation in metric spaces},
   JOURNAL = {Algebra i Analiz},
  FJOURNAL = {Rossi\u{\i}skaya Akademiya Nauk. Algebra i Analiz},
    VOLUME = {16},
      YEAR = {2004},
    NUMBER = {6},
     PAGES = {128--161},
      ISSN = {0234-0852},
   MRCLASS = {53C20 (53C23 54E35)},
  MRNUMBER = {2117451},
MRREVIEWER = {Koichi\ Nagano},
       DOI = {10.1090/S1061-0022-05-00888-5},
       URL = {https://doi.org/10.1090/S1061-0022-05-00888-5},
}

@article {ohta-gradient-flows-on-wasserstein-spaces,
    AUTHOR = {Ohta, Shin-ichi},
     TITLE = {Gradient flows on {W}asserstein spaces over compact
              {A}lexandrov spaces},
   JOURNAL = {Amer. J. Math.},
  FJOURNAL = {American Journal of Mathematics},
    VOLUME = {131},
      YEAR = {2009},
    NUMBER = {2},
     PAGES = {475--516},
      ISSN = {0002-9327,1080-6377},
   MRCLASS = {53C23 (49Q20)},
  MRNUMBER = {2503990},
MRREVIEWER = {C\'{e}dric\ Villani},
       DOI = {10.1353/ajm.0.0048},
       URL = {https://doi.org/10.1353/ajm.0.0048},
}

@misc{quantitative-stability-of-wasserstein-barycenters,
      title={Quantitative Stability of Wasserstein Barycenters over Alexandrov Spaces with Lower Curvature Bounds}, 
      author={Bang-Xian Han and Zhuo-Nan Zhu},
      year={2026},
      eprint={2605.25448},
      archivePrefix={arXiv},
      primaryClass={math.MG},
      url={https://arxiv.org/abs/2605.25448}, 
}

@article {otsu-shioya,
    AUTHOR = {Otsu, Yukio and Shioya, Takashi},
     TITLE = {The {R}iemannian structure of {A}lexandrov spaces},
   JOURNAL = {J. Differential Geom.},
  FJOURNAL = {Journal of Differential Geometry},
    VOLUME = {39},
      YEAR = {1994},
    NUMBER = {3},
     PAGES = {629--658},
      ISSN = {0022-040X,1945-743X},
   MRCLASS = {53C23 (53C20)},
  MRNUMBER = {1274133},
MRREVIEWER = {Zhongmin\ Shen},
       URL = {http://projecteuclid.org/euclid.jdg/1214455075},
}

@book {Kapovitch-Petrunin-Alexander,
    AUTHOR = {Alexander, Stephanie and Kapovitch, Vitali and Petrunin,
              Anton},
     TITLE = {Alexandrov geometry---foundations},
    SERIES = {Graduate Studies in Mathematics},
    VOLUME = {236},
 PUBLISHER = {American Mathematical Society, Providence, RI},
      YEAR = {[2024] \copyright 2024},
     PAGES = {xvii+282},
      ISBN = {[9781470473020]; [9781470475369]; [9781470475352]},
   MRCLASS = {53C23 (30Lxx 53-02 53C45)},
  MRNUMBER = {4734965},
}

@book {burago-burago-ivanov,
    AUTHOR = {Burago, Dmitri and Burago, Yuri and Ivanov, Sergei},
     TITLE = {A course in metric geometry},
    SERIES = {Graduate Studies in Mathematics},
    VOLUME = {33},
 PUBLISHER = {American Mathematical Society, Providence, RI},
      YEAR = {2001},
     PAGES = {xiv+415},
      ISBN = {0-8218-2129-6},
   MRCLASS = {53C23},
  MRNUMBER = {1835418},
MRREVIEWER = {Mario\ Bonk},
       DOI = {10.1090/gsm/033},
       URL = {https://doi.org/10.1090/gsm/033},
}

@book {Pap14,
    AUTHOR = {Papadopoulos, Athanase},
     TITLE = {Metric spaces, convexity and non-positive curvature},
    SERIES = {IRMA Lectures in Mathematics and Theoretical Physics},
    VOLUME = {6},
   EDITION = {Second},
 PUBLISHER = {European Mathematical Society (EMS), Z\"urich},
      YEAR = {2014},
     PAGES = {xii+309},
      ISBN = {978-3-03719-132-3},
   MRCLASS = {53-01 (53C21 53C70 54E35 57M50)},
  MRNUMBER = {3156529},
       DOI = {10.4171/132},
       URL = {https://doi-org.ezproxy.uniandes.edu.co/10.4171/132},
}

@article{EH98,
  author  = {Eschenburg, Jost-Hinrich and Heintze, Ernst},
  title   = {Unique decomposition of {Riemannian} manifolds},
  journal = {Proceedings of the American Mathematical Society},
  volume  = {126},
  number  = {10},
  year    = {1998},
  pages   = {3075--3078},
  doi     = {10.1090/S0002-9939-98-04630-9}
}

@book{San15,
  author    = {Santambrogio, Filippo},
  title     = {Optimal Transport for Applied Mathematicians:
               Calculus of Variations, {PDEs}, and Modeling},
  series    = {Progress in Nonlinear Differential Equations
               and Their Applications},
  volume    = {87},
  publisher = {Birkh{\"a}user},
  address   = {Cham},
  year      = {2015},
  doi       = {10.1007/978-3-319-20828-2}
}

@article {cav-hues15,
    AUTHOR = {Cavalletti, Fabio and Huesmann, Martin},
     TITLE = {Existence and uniqueness of optimal transport maps},
   JOURNAL = {Ann. Inst. H. Poincar\'e{} C Anal. Non Lin\'eaire},
  FJOURNAL = {Annales de l'Institut Henri Poincar\'e{} C. Analyse Non
              Lin\'eaire},
    VOLUME = {32},
      YEAR = {2015},
    NUMBER = {6},
     PAGES = {1367--1377},
      ISSN = {0294-1449,1873-1430},
   MRCLASS = {49Q20},
  MRNUMBER = {3425266},
MRREVIEWER = {Luca\ Granieri},
       DOI = {10.1016/j.anihpc.2014.09.006},
       URL = {https://doi-org.ezproxy.uniandes.edu.co/10.1016/j.anihpc.2014.09.006},
}

@article {BSTV26smooth,
    AUTHOR = {Balogh, Zolt\'an M. and Str\"oher, Eric and Titkos, Tam\'as
              and Virosztek, D\'aniel},
     TITLE = {Wasserstein rigidity over {$\Bbb R^n$} with smooth norms},
   JOURNAL = {Mathematika},
  FJOURNAL = {Mathematika. A Journal of Pure and Applied Mathematics},
    VOLUME = {72},
      YEAR = {2026},
    NUMBER = {4},
     PAGES = {Paper No. e70132, 40},
      ISSN = {0025-5793,2041-7942},
   MRCLASS = {46B20 (49Q22 54E40)},
  MRNUMBER = {5139708},
       DOI = {10.1112/mtk.70132},
       URL = {https://doi-org.ezproxy.uniandes.edu.co/10.1112/mtk.70132},
}

@article{BKTV25,
   title={Isometric rigidity of the Wasserstein space over the plane with the maximum metric},
   ISSN={1496-4279},
   url={http://dx.doi.org/10.4153/S0008414X25101053},
   DOI={10.4153/s0008414x25101053},
   journal={Canadian Journal of Mathematics},
   publisher={Canadian Mathematical Society},
   author={Balogh, Zoltán M. and Kiss, Gergely and Titkos, Tamás and Virosztek, Dániel},
   year={2025},
   pages={1–30} }

\enlargethispage{3\baselineskip}
\vspace{2mm}\noindent
\begin{minipage}[t]{0.32\textwidth}
\raggedright\footnotesize
\textbf{Mohammad Alattar}\\
Department of Pure Mathematics
and Mathematical Statistics\\
University of Cambridge\\
Centre for Mathematical Sciences\\
Wilberforce Road\\
Cambridge CB3 0WB\\
United Kingdom\\
maa254@cam.ac.uk
\end{minipage}\hfill
\begin{minipage}[t]{0.32\textwidth}
\raggedright\footnotesize
\textbf{Mauricio Che}\\
Department of Mathematics\\
Universidad de los Andes\\
Carrera 1 \# 18A - 12, Bloque H\\
111711 Bogot\'a\\
Colombia\\
m.che@uniandes.edu.co
\end{minipage}\hfill
\begin{minipage}[t]{0.32\textwidth}
\raggedright\footnotesize
\textbf{David Lenze}\\
Institut f\"ur Algebra und Geometrie\\
Fakult\"at f\"ur Mathematik\\
Karlsruher Institut f\"ur Technologie\\
Englerstr. 2\\
76131 Karlsruhe\\
Germany\\
david.lenze@kit.edu\\
math@davidlenze.uk
\end{minipage}

\end{document}